\documentclass[12pt,a4paper]{article}
\usepackage[utf8]{inputenc}
\usepackage[T1]{fontenc}
\usepackage[english]{babel}
\usepackage{amsmath,amssymb,amsthm}
\usepackage{geometry}
\usepackage{lmodern}
\usepackage{microtype}
\usepackage{booktabs}
\usepackage[hidelinks]{hyperref}
\theoremstyle{plain}
\newtheorem{theorem}{Theorem}[section]
\newtheorem{proposition}[theorem]{Proposition}
\newtheorem{corollary}[theorem]{Corollary}
\newtheorem{lemma}[theorem]{Lemma}
\theoremstyle{definition}

\newtheorem{example}[theorem]{Example}
\theoremstyle{remark}
\newtheorem{remark}[theorem]{Remark}

\newcommand{\T}{\mathbb{T}}

\newcommand{\Z}{\mathbb{Z}}
\newcommand{\PP}{\mathbb{P}}
\newcommand{\EE}{\mathbb{E}}

\title{\textbf{Almost Sure Rates for Ergodic Averages\\
along Random and Lacunary Sequences:\\
Local versus Global Spectral Conditions}}

\author{%
  R.~Ernst\thanks{%
    \texttt{romuald.ernst@univ-littoral.fr}.
    Laboratoire de Math\'ematiques Pures et Appliqu\'ees Joseph Liouville EA~2597,
    Universit\'e du Littoral C\^ote d'Opale, F-62228 Calais, France.}
  \and
  D.~Schneider\thanks{%
    \texttt{dominique.schneider@univ-littoral.fr}.
    Laboratoire de Math\'ematiques Pures et Appliqu\'ees Joseph Liouville EA~2597,
    Universit\'e du Littoral C\^ote d'Opale, F-62228 Calais, France.}
}

\date{December 2026}

\begin{document}
\maketitle

\begin{abstract}
We give explicit almost sure rates of convergence for the ergodic averages $N^{-1}\sum_{k<N}T^{n_k}f$, $T$ a
contraction of $L^2(\mu)$, along random and lacunary sequences $(n_k)$. In the random models, under the stated
assumptions on the windows or the selection probabilities, the only spectral hypothesis is a local H\"older
condition of order $\beta$ at $\theta=0$ on a spectral majorant of $f-Pf$, where $P$ projects onto the fixed
points of $T$. One event of probability one serves for every contraction and every such $f$. In our main model,
independent uniform choices in disjoint windows of $L_k$ consecutive integers perturb a deterministic sequence
of polynomial growth, such as $\lfloor k^a\rfloor$. For $L_k\asymp k^\delta$, we obtain the exponent
$\min(\delta\min(\beta,2)/2,1/2)$ without Diophantine assumptions. This exponent is optimal over the class
of admissible base points and windows. For Bernoulli selections, including Cram\'er's model of the primes,
we extend an example of Darwiche and the second author and control the fluctuation at the scale
$\sqrt{P_N}$, $P_N=\sum_{k<N}p_k$. The fluctuation bounds rest on simultaneous control of random trigonometric
polynomials over a dyadic partition. In both random models, the power $n^{-1/2}$ in the number $n$ of
terms, reached for suitable windows and densities, cannot be improved. For
Hadamard lacunary sequences the picture is opposite: the global condition $|\hat\sigma_f(h)|=O(1/\log(e+|h|))$
gives the rate $o\bigl(N^{-1/2}(\log N)^{3/2}(\log\log N)^{(1+\eta)/2}\bigr)$ for every $\eta>0$, whereas the local
H\"older condition and the Rajchman property do not suffice in general, even together. For these lacunary sequences under
the Fourier decay condition, and in three random settings where the power $n^{-1/2}$ is reached, we characterise the positive
non-decreasing normalisations $\lambda$ for which the centred partial sums are universally $o(\lambda(n))$ almost
everywhere. The criterion is $\sum_{n\geq2}(\log n)^2/\lambda(n)^2<\infty$. In the slower regimes, for polynomial
windows and power densities, the power exponents are optimal.
\end{abstract}

\noindent\textbf{Keywords.}
Ergodic averages; random sequences; Bernoulli selectors; Cram\'er model; random perturbations;
almost sure convergence; rates of convergence; spectral measure; dyadic chaining;
random trigonometric polynomials; lacunary sequences; Fourier decay; Rajchman measures.

\medskip
\noindent\textbf{MSC 2020.}
37A30, 37A50, 60F15, 42A55, 42A61, 47A35.

\noindent\textbf{arXiv.}
math.DS (primary); math.PR, math.CA.

\tableofcontents

\section{Introduction}\label{sec:intro}

Let $(n_k)_{k\geq0}$ be an increasing sequence of integers, $T$ a contraction of $L^2(\mu)$ and
$f\in L^2(\mu)$. We study the almost sure rate of convergence of $N^{-1}\sum_{k<N}T^{n_k}f$ when
$(n_k)$ is random, in two models, and when $(n_k)$ is a deterministic lacunary sequence, in a third
model. For the random models, under the stated assumptions on the windows or on the selection
probabilities, a local spectral condition at $\theta=0$ suffices. For lacunary sequences a global Fourier decay condition
provides a sufficient criterion and the local condition does not suffice in general.

\paragraph{Model I: Bernoulli selections.} Let $(X_k)_{k\geq0}$ be independent Bernoulli variables
with $\PP(X_k=1)=p_k$, $\sum_kp_k=\infty$, and let $(a_n)$ enumerate $\{k:X_k=1\}$. For instance,
$p_k=1/\log k$ for $k\ge3$, with $p_0=p_1=p_2=1$, gives Cram\'er's random model of the primes~\cite{Cramer36}.

\paragraph{Model II: window perturbations.} Let $(u_k)$ be a strictly increasing sequence of
non-negative integers, e.g.\ $u_k=\lfloor k^a\rfloor$ with $a>1$, and $(l_k)$ integers with $0\leq l_k<u_{k+1}-u_k$.
Let $(n_k)$ be independent, with $n_k$ uniform on $\{u_k,\ldots,u_k+l_k\}$, a window of length $L_k=l_k+1$.
We call the left endpoint $u_k$ the base point of this window. The windows are
disjoint, so $(n_k)$ is strictly increasing and the position of each term is controlled. The smaller
the windows, the closer the sequence is to $(u_k)$, and the more delicate the problem.

\paragraph{Model III: lacunary sequences.} Let $(v_k)$ be Hadamard lacunary, $v_{k+1}\geq q\,v_k$ with
$q>1$, for instance $v_k=a^k$. There is no randomisation, and such sequences have the strong sweeping out
property~\cite{ABJLRW96}: no pointwise ergodic theorem holds along them for all bounded functions.

\paragraph{Main results at a glance.} (i) For admissible windows of length $L_k\asymp(k+1)^\delta$ based at
arbitrary points $u_k$ of polynomial growth, the rate is $N^{-\min(\delta\min(\beta,2)/2,1/2)}$ up to logarithms.
The exponent is optimal over this class (Theorem~\ref{th:modelII}, Propositions~\ref{prop:barrierII} and~\ref{prop:rII}).
(ii) Along Hadamard lacunary sequences, the decay condition $|\hat\sigma_f(h)|=O(1/\log(e+|h|))$ gives the rate
$o\bigl(N^{-1/2}(\log N)^{3/2}(\log\log N)^{(1+\eta)/2}\bigr)$ for every $\eta>0$. The endpoint $\eta=0$ fails
in the class of all contractions (Theorems~\ref{th:modelIII} and~\ref{th:tandori}). Along $2^k$, a bounded
observable on an ergodic system may have an absolutely continuous spectral measure vanishing near zero
and averages diverging almost everywhere (Example~\ref{ex:gap}).
(iii) Under the respective hypotheses of Theorems~\ref{th:tandori} and~\ref{th:exact}, the universal
$o(\lambda(n))$ estimate for centred sums holds for a positive non-decreasing $\lambda$ if and only if
$\sum_{n\ge2}(\log n)^2/\lambda(n)^2<\infty$.
(iv) The fluctuation bounds rest on simultaneous control of random trigonometric polynomials over
a whole dyadic partition (Lemma~\ref{lem:partition}).

\paragraph{Related work.}
Universal ergodic theorems along random sequences go back to Bourgain~\cite[Section~8]{Bourgain88}. The
mechanism used here for the random part --- a uniform estimate on random trigonometric polynomials,
transferred to all systems by a spectral lemma, after subtracting the expectation --- is classical.
Durand and Schneider~\cite{DS03} studied random subsequences and random weights in a universal
framework with an expectation decomposition, Gaussian and spectral tools; uniform estimates for
random polynomials are due to Weber~\cite{Weber00}, Fan and Schneider~\cite{FS03} and Cohen and
Cuny~\cite{CC06a,CC06b}. For random times of polynomial growth, as in Model~II, the universal
convergence of series in \cite[Theorem~4.11]{CC06b}, combined with Kronecker's lemma, yields, for isometries, fluctuation bounds of order
$\sqrt N(\log N)^{3/2}\Lambda_\eta(N)$, which is also the order given by a uniform estimate on each block
(Remark~\ref{rem:fluct}). Lemma~\ref{lem:partition}, which controls simultaneously the sums of squares over a
whole dyadic partition, lowers this logarithmic factor by $(\log N)^{1/2}$, for arbitrary contractions
(Theorem~\ref{th:fluct}). For the Bernoulli selectors of Model~I, the universal theorem of
Cohen and Lin on random series $\sum_k\xi_kT^kf$~\cite[Theorem~4.2]{CL05} gives a fluctuation
estimate at the scale $\sqrt{P_N}$ (Remark~\ref{rem:CL}). We combine Lemma~\ref{lem:partition}
with symmetrisation to obtain a smaller logarithmic factor for arbitrary $(p_k)$ with $P_N\to\infty$
(Theorem~\ref{th:fluctI}). Choi and Reinhold-Larsson~\cite{ChoiReinhold21} study universal pointwise
convergence along randomly perturbed times $n_k+\delta_k$. In Model~II we obtain explicit rates for
independent uniform choices in disjoint windows. For the expectation we also use classical tools, including
the spectral estimate of the Ces\`aro kernel~\cite{Gaposhkin77,Kachurovskii96}, a positive envelope, and, in an
elementary form, the dyadic chaining behind the maximal inequalities of M\'oricz~\cite{Moricz76} and the
summation of G\'al and Koksma~\cite{GalKoksma50}.

The closest antecedent for Model~I is \cite[Example~6]{DS20}. There, for the Cram\'er model
$p_k=1/\log k$ and a contraction $T$ of $L^2$, the averages are split into an expectation and a
fluctuation, the fluctuation is shown to be $o\bigl(\sqrt N(\log N)^H\bigr)$, $H>2$, by a uniform estimate
of~\cite{CC06a}, and Abel summation transfers a rate $\sum_{k\leq N}T^kf=o(N^b)$, $\frac12<b\leq1$,
assumed on $f$, to the averages along the selected integers. Our treatment of Model~I follows the same
mechanism.

Rates of pointwise convergence along deterministic sequences are also known. Durand and
Schneider~\cite{FDS02} obtain rates for weighted averages $\sum_{k<N}\theta(k)T^{u_k}f$ under uniform
estimates of the weighted exponential sums; Cohen and Lin~\cite{CL03} derive pointwise laws of large
numbers with rates from norm estimates; Boukhari~\cite{Boukhari14} studies, under spectral conditions,
the averages $N^{-1}\sum_{k<N}\EE[U^{S_k}f]$ along a random walk $(S_k)$, which are close to the
expectation part of Model~II but do not concern almost every realisation. Weighted ergodic averages
for contractions of $L^2$, with general weights and normalisations, are treated by Darwiche and
Schneider~\cite{DS20}. Krause and Sun~\cite{KrauseSun} prove pointwise convergence along
$\lfloor n^c\rfloor$, $1<c<7/6$, including the $L^1$ endpoint, with quantitative jump-counting, variation and
oscillation estimates; Krause and Zorin-Kranich~\cite{KZK15} prove a random pointwise ergodic theorem
with Hardy field weights, and Burstein, Catani and Krause~\cite{BCK26} prove that, almost surely, the
ergodic averages along random sequences of quadratic growth converge almost everywhere for every
integrable function. Our question is the rate of decay of the pointwise error relative to the limit,
under a spectral regularity assumption on $f-Pf$.

\paragraph{Contribution: window perturbations.} The main result concerns Model~II. Under the local
condition $\nu\{|\theta|\leq t\}\lesssim t^\beta$, the averages along the window perturbations converge almost
surely, as soon as the windows grow fast enough (for instance $L_k\geq(\log(k+2))^c$ with
$c>1/\min(\beta,2)$), at an explicit rate depending only on the window sizes, without any Diophantine assumption on the
base points $u_k$, in the polynomial growth setting (Proposition~\ref{prop:WII}, Theorem~\ref{th:modelII}).
For windows $L_k\asymp(k+1)^\delta$ and $\beta':=\min(\beta,2)$, the rate is $N^{-r_{\mathrm{II}}}$ up to
logarithms, with
\[
  r_{\mathrm{II}}=\min\Bigl(\frac{\delta \beta'}2,\frac12\Bigr),
\]
and this exponent cannot be improved when the base points are arbitrary: for $\delta \beta'<1$, an explicit
choice of base points and a rotation of a compact group show that no better power holds (Proposition~\ref{prop:rII}),
and for $\delta \beta'\geq1$ the power $N^{-1/2}$ is produced by the selection noise
(Proposition~\ref{prop:barrierII}). In particular, the windows $L_k\asymp k^{1/\beta'}$ give the rate $N^{-1/2}$ up
to logarithms (Corollary~\ref{cor:windows}); their compatibility with the gaps of $\lfloor k^a\rfloor$ is
described in Example~\ref{ex:ka}.

\paragraph{Comparison: Bernoulli selections.} For Model~I, we give an explicit spectral version of
\cite[Example~6]{DS20}: condition~\eqref{eq:Hbeta} yields the rate of the Ces\`aro sums
(Proposition~\ref{prop:ES}), with explicit logarithms and including the endpoint $b=\frac12$, for general
non-increasing $p_k$ (Theorem~\ref{th:modelI}; the Cram\'er model in Example~\ref{ex:cramer}), and the
fluctuation is controlled at the scale $\sqrt{P_N}$ (Theorem~\ref{th:fluctI}). For $p_k=(k+1)^{-\alpha}$, the rate in the
number $n$ of terms is $o(n^{-r+\eta'})$ for every $\eta'>0$, with $r=\min\bigl(\beta/(2(1-\alpha)),1/2\bigr)$
and $0\leq\alpha<1$. For $\beta<1-\alpha$, the optimal power follows from a rotation of a compact
group (Proposition~\ref{prop:smallbeta}). For $\beta\geq1-\alpha$ and $0<\alpha<1$, the selection
noise prevents any universal improvement of the power $n^{-1/2}$ (Proposition~\ref{prop:barrierI}). The
rates for Ces\`aro sums that we use are proved in Section~\ref{sec:setting} by a multiscale argument
(Proposition~\ref{prop:ES}).

\paragraph{Lacunary sequences.} For Model~III (Section~\ref{sec:modelIII}), we show that the local
condition~\eqref{eq:Hbeta} is not the right one. If $|\hat\sigma_f(h)|=O(1/\log(e+|h|))$, which holds under
polynomial decay of $\hat\sigma_f$, then the lacunary block sums satisfy
$\|\sum_{m\leq k<n}T^{v_k}f\|_2^2\leq K(n-m)$, uniformly in the position $m$ of the block
(Proposition~\ref{prop:blockIII}), and a G\'al--Koksma type lemma~\cite{GalKoksma50} gives the rate
$o\bigl(N^{-1/2}(\log N)^{3/2}(\log\log N)^{(1+\eta)/2}\bigr)$ (Theorem~\ref{th:modelIII}), for instance for
observables with polynomially decaying correlations. Tandori's theorem~\cite{Tandori57} gives the
necessity in the following exact criterion. For positive non-decreasing $\lambda$, $S_N^vf=o(\lambda(N))$
holds for all $(T,f)$ satisfying the decay condition if and only if $\sum_n(\log n)^2/\lambda(n)^2<\infty$
(Theorem~\ref{th:tandori}). An
explicit Cantor-type measure, non-atomic and satisfying~\eqref{eq:Hbeta}, invariant under multiplication
by $6$, gives averages along $6^k$ which stay bounded away from zero and converge to a non-zero limit
(Example~\ref{ex:cantor}). The Rajchman property of $\sigma_f$ does not suffice either: by the strong
sweeping out property, there are bounded functions with absolutely continuous spectral measure whose
averages along a given lacunary sequence diverge almost everywhere, although they tend to $0$ in $L^2$
(Example~\ref{ex:rajchman}). For the particular sequence $v_k=2^k$, the spectral measure can even be chosen to
vanish near $\theta=0$, so that~\eqref{eq:Hbeta} holds for every $\beta$ (Example~\ref{ex:gap}). The obstruction lies in the passage from convergence in norm to convergence
almost everywhere.

\paragraph{Universality and exact normalisations.} All rates for the random models are universal: one
event of probability one serves for every contraction and every $f$ satisfying~\eqref{eq:Hbeta}. In the
three settings of Theorem~\ref{th:exact}, the positive non-decreasing normalisations $\lambda$ for which
$\sum_{i\leq n}T^{t_i}(f-Pf)=o(\lambda(n))$ universally are exactly those with
$\sum_n(\log n)^2/\lambda(n)^2<\infty$. As in the lacunary case, Tandori's construction yields necessity.
The rates $n^{-1/2}\log n\,\Lambda_\eta(n)$ are optimal up to a factor $(\log\log n)^{\eta/2}$
and fail for $\eta=0$. When the expectation dominates, only the power exponents are shown to be optimal.

\paragraph{Organisation.} Section~\ref{sec:setting} gathers the tools and proves the rates for Ces\`aro sums;
Section~\ref{sec:fluct} proves the partition estimate and the resulting bound for the fluctuation. Model~I is
treated in Section~\ref{sec:modelI}, before the main Model~II in Section~\ref{sec:modelII}, because its compact
group rotation (Lemma~\ref{lem:kronecker}) is also used for the windows; Model~III is treated in
Section~\ref{sec:modelIII}. Section~\ref{sec:log} gives the exact criteria for lacunary and random sequences.

\section{Setting and Tools}\label{sec:setting}

\subsection{Spectral majorants and the H\"older condition}

Throughout the paper the torus $\T=\mathbb R/\Z$ is identified with the interval $]-1/2,1/2]$, and we
write $e(\theta):=e^{2\pi i\theta}$. \emph{All spectral measures are finite positive Borel measures on
$\T=\,]-1/2,1/2]$, written in the variable $\theta$}; the point $\theta=0$ corresponds to the eigenvalue
$1$, and $\theta=1/2$ to the eigenvalue $-1$. A real number is read modulo~$1$ through its representative
in $]-1/2,1/2]$, and, for $t\in\mathbb R$, $\|t\|$ denotes the distance from $t$ to the nearest
integer. Since $|1-e(\theta)|=2\sin(\pi|\theta|)$,
\begin{equation}\label{eq:dist}
  4|\theta|\leq|1-e(\theta)|\leq2\pi|\theta|,\qquad\theta\in\T .
\end{equation}
By the Sz.-Nagy dilation theorem~\cite{SzNF}, $p(T)=P_{L^2(\mu)}p(\widehat T)|_{L^2(\mu)}$ for every
polynomial $p$, where $\widehat T$ is a unitary dilation of $T$. Let $\sigma_f$ be the spectral measure of
$f$ with respect to $\widehat T$, so that $\int_\T e(n\theta)\,d\sigma_f(\theta)=\langle\widehat T^nf,f\rangle
=\langle T^nf,f\rangle$ for $n\geq0$; then $\|p(T)f\|_2^2\leq\int_\T|p(e(\theta))|^2d\sigma_f(\theta)$, with
$\sigma_f(\T)=\|f\|_2^2$. A finite
positive measure $\nu$ on $\T$ with $\|p(T)f\|_2^2\leq\int_\T|p(e(\theta))|^2d\nu(\theta)$ for every
polynomial $p$ is called a \emph{spectral majorant} of $f$; $\sigma_f$ is one. For $\beta>0$ we consider
the H\"older condition at $\theta=0$:
\begin{equation*}\label{eq:Hbeta}
  \nu\bigl(\{\theta\in\T:|\theta|\leq\delta\}\bigr)\leq C\delta^\beta,\qquad0<\delta\leq\tfrac12,
  \tag{$\mathrm H_\beta$}
\end{equation*}
which implies $F(t):=\nu(\{|\theta|\leq t\})\leq Ct^\beta$ for all $t\geq0$, since $F(t)=F(1/2)\leq C2^{-\beta}\leq
Ct^\beta$ for $t>1/2$, and $\nu(\{0\})=0$. Let $P$ be the orthogonal projection onto $\{g:Tg=g\}$. We say that $f$
satisfies~\eqref{eq:Hbeta} if $f-Pf$ admits a spectral majorant satisfying~\eqref{eq:Hbeta}. Since
$T^kPf=Pf$ for every $k$, the component $Pf$ is left unchanged by all the averages below, and we may
assume $Pf=0$. Whether the averages of $f-Pf$ then tend to $0$ depends on the further assumptions
(see Remark~\ref{rem:growth}).

\subsection{Tools}

\paragraph{Weights with summable inverses.}
In the Beppo Levi arguments below we use, along the dyadic times $2^j$, positive weights
$(w_j)_{j\geq0}$ with $\sum_j1/w_j<\infty$, and, for $N\geq1$, we write $j_N$ for the least integer $j\geq0$ with
$N\leq2^j$. The classical choice $w_j=(j+1)^{1+\varepsilon}$ produces factors $(\log N)^{(1+\varepsilon)/2}$. We use
instead, for $\eta>0$, $w_j:=(j+2)\bigl(\log(j+2)\bigr)^{1+\eta}$, for which $\sqrt{w_{j_N}}\leq C\,\Lambda_\eta(N)$, where
\begin{equation}\label{eq:Lambda}
  \Lambda_\eta(N):=\bigl(\log(N+3)\bigr)^{1/2}\bigl(\log\log(N+3)\bigr)^{(1+\eta)/2},\qquad N\geq0 .
\end{equation}
All rates below are stated with $\Lambda_\eta$, for every $\eta>0$. For the rates which follow directly
from Lemma~\ref{lem:dyadic}, replacing $\Lambda_\eta(N)$ by $\sqrt{w_{j_N}}$ gives the corresponding
statements for an arbitrary choice of weights with summable inverses.

\begin{lemma}[Dyadic prefixes]\label{lem:dyadic}
Let $(\zeta_k)_{k\geq0}$ be a sequence in $L^2(\mu)$, $Z_N:=\sum_{k<N}\zeta_k$, and $Z_I:=\sum_{k\in I}\zeta_k$ for a
finite interval $I$ of integers. For $0\leq r\leq j$, let $\mathcal D_r^j$ be the partition of $[0,2^j)$ into the $2^{j-r}$
intervals $[i2^r,(i+1)2^r)$.
\begin{enumerate}
\item[(a)] For every $j\geq0$,
\[
  \Bigl\|\max_{1\leq n\leq2^j}|Z_n|\Bigr\|_2\leq\sum_{r=0}^j\Bigl(\sum_{I\in\mathcal D_r^j}\|Z_I\|_2^2\Bigr)^{1/2}.
\]
  In particular, if $G:\mathbb N^*\to[0,\infty)$ is a function such that $\|Z_I\|_2^2\leq G(|I|)$ for all these intervals, the right-hand side is at most
  $\sum_{r=0}^j\bigl(2^{j-r}G(2^r)\bigr)^{1/2}$.
\item[(b)] Let $(w_j)$ be positive weights with $\sum_j1/w_j<\infty$, and $c_j>0$ with
  $\|\max_{1\leq n\leq2^j}|Z_n|\|_2\leq c_j$ for every $j\geq0$. Then $Z_N=o\bigl(c_{j_N}\sqrt{w_{j_N}}\bigr)$ $\mu$-almost surely.
\end{enumerate}
\end{lemma}

\begin{proof}
(a) Let $1\leq n\leq2^j$, and write $n=2^{r_1}+\cdots+2^{r_s}$ with $r_1>\cdots>r_s$. For $1\leq i\leq s$, the interval
$I_i:=[2^{r_1}+\cdots+2^{r_{i-1}},\,2^{r_1}+\cdots+2^{r_i})$ has length $2^{r_i}$ and starts at a multiple of $2^{r_i}$, so it
belongs to $\mathcal D_{r_i}^j$; these intervals are disjoint, with union $[0,n)$. Hence
$|Z_n|\leq\sum_i|Z_{I_i}|\leq\sum_{r=0}^j\bigl(\sum_{I\in\mathcal D_r^j}|Z_I|^2\bigr)^{1/2}$ for every $n\leq2^j$, and Minkowski's
inequality gives the claim. The second assertion follows, since $\mathcal D_r^j$ consists of $2^{j-r}$ intervals of
length $2^r$.

(b) By the Beppo Levi theorem,
\[
  \int\sum_{j\geq0}\frac{\max_{1\leq n\leq2^j}|Z_n|^2}{c_j^2\,w_j}\,d\mu\leq\sum_{j\geq0}\frac1{w_j}<\infty ,
\]
hence $\max_{1\leq n\leq2^j}|Z_n|=o\bigl(c_j\sqrt{w_j}\bigr)$ almost surely, and $|Z_N|\leq\max_{1\leq n\leq2^{j_N}}|Z_n|$.
\end{proof}

Only the block bounds for the dyadic intervals $[i2^r,(i+1)2^r)$ are used, whatever their position, and no
superadditivity or doubling condition is needed. If $G(L)=KL$, part~(a) gives
$\|\max_{n\leq2^j}|Z_n|\|_2\leq\sqrt K\,(j+1)\,2^{j/2}$, the classical Rademacher--Menshov order; if $G(L)=KL^\alpha$ with
$\alpha>1$, the sum is geometric and $\|\max_{n\leq2^j}|Z_n|\|_2\leq C_\alpha\sqrt K\,2^{j\alpha/2}$. These two cases
recover the maximal inequalities of M\'oricz~\cite[Theorems~1 and~3]{Moricz76}; below, the lemma itself is applied, also with
other functions $G$ (Proposition~\ref{prop:ES}). Part~(b) is the summation
of G\'al and Koksma~\cite{GalKoksma50}; see~\cite[Section~8.4]{Weber09}.

\paragraph{The Ces\`aro kernel.} Let $M_L:=\frac1L\sum_{i<L}T^i$ and $F_L(\theta):=\frac1L\sum_{i<L}e(i\theta)$, a
normalised Dirichlet kernel; since $|\sum_{i<L}e(i\theta)|\leq2/|1-e(\theta)|\leq1/(2|\theta|)$ by~\eqref{eq:dist},
\[
  |F_L(\theta)|\leq\min\Bigl(1,\frac1{2L|\theta|}\Bigr),\qquad\theta\in\T .
\]
For $L\geq1$ let
\[
  \kappa_\beta(L):=
  \begin{cases}
    L^{-\beta}, & 0<\beta<2,\\
    L^{-2}(1+\log L), & \beta=2,\\
    L^{-2}, & \beta>2.
  \end{cases}
\]

\begin{lemma}\label{lem:dirichlet}
Let $f$ satisfy~\eqref{eq:Hbeta} with $Pf=0$. Then
\[
  \|M_Lf\|_2^2\leq\int_\T\min\bigl(1,(2L|\theta|)^{-1}\bigr)^2d\nu(\theta)\leq C_\beta\,\kappa_\beta(L),
\]
where $C_\beta$ depends only on $\beta$, $C$ and $\nu(\T)$.
\end{lemma}

\begin{proof}
For $L=1$ the integral is at most $\nu(\T)$, and we let $L\geq2$. Write $t=|\theta|$. The part $t\leq1/L$ contributes at most $F(1/L)\leq CL^{-\beta}$. On $t>1/L$, the integrand
is at most $(2L)^{-2}t^{-2}$, and integration by parts gives
$\int_{(1/L,1/2]}t^{-2}dF\leq4\nu(\T)+2C\int_{1/L}^{1/2}t^{\beta-3}dt$, which is $O(L^{2-\beta})$ if $\beta<2$,
$O(1+\log L)$ if $\beta=2$, and $O(1)$ if $\beta>2$.
\end{proof}

\begin{proposition}[Rates for Ces\`aro sums]\label{prop:ES}
Let $f$ satisfy~\eqref{eq:Hbeta} with $Pf=0$, $S_n:=\sum_{k<n}T^kf$, and
\[
  d_\beta(n):=
  \begin{cases}
    n^{1-\beta/2}, & 0<\beta<1,\\
    n^{1/2}\log(n+2), & \beta=1,\\
    n^{1/2}, & \beta>1.
  \end{cases}
\]
Then $\|\max_{k\leq n}|S_k|\|_2\leq C\,d_\beta(n)$ for $n\geq1$, where $C$ does not depend on $n$, and, for every
$\eta>0$, $S_n=o(\rho(n))$ $\mu$-almost surely, with $\rho(n):=d_\beta(n)\,\Lambda_\eta(n)$.
\end{proposition}

\begin{proof}
For $m\geq0$ and $L\geq1$, $S_{m+L}-S_m=T^m(LM_Lf)$, so Lemma~\ref{lem:dirichlet} gives
$\|S_{m+L}-S_m\|_2\leq C_\beta^{1/2}L\sqrt{\kappa_\beta(L)}$, whatever the position $m$ of the block. Lemma~\ref{lem:dyadic}(a),
with $G(L):=C_\beta L^2\kappa_\beta(L)$, gives, for $J\geq0$,
\[
  \Bigl\|\max_{k\leq2^J}|S_k|\Bigr\|_2\leq C_\beta^{1/2}\sum_{r=0}^J\bigl(2^{J-r}\,4^r\kappa_\beta(2^r)\bigr)^{1/2}
  =C_\beta^{1/2}\,2^{J/2}\sum_{r=0}^J2^{r/2}\sqrt{\kappa_\beta(2^r)} .
\]
The term $2^{r/2}\sqrt{\kappa_\beta(2^r)}$ is $2^{r(1-\beta)/2}$ if $\beta<1$, $1$ if $\beta=1$, and at most
$C2^{-r(\min(\beta,2)-1)/2}\sqrt{1+r}$ if $\beta>1$; the sum is therefore $O(2^{J(1-\beta)/2})$, $O(J+1)$ and $O(1)$
respectively, and $\|\max_{k\leq2^J}|S_k|\|_2\leq C\,d_\beta(2^J)$. Since $2^{j_n}<2n$, this gives
$\|\max_{k\leq n}|S_k|\|_2\leq C\,d_\beta(2^{j_n})\leq C'd_\beta(n)$, and Lemma~\ref{lem:dyadic}(b), with $c_J:=C\,d_\beta(2^J)$,
gives $S_n=o\bigl(d_\beta(2^{j_n})\sqrt{w_{j_n}}\bigr)=o\bigl(d_\beta(n)\Lambda_\eta(n)\bigr)$.
\end{proof}

For the correspondence between the H\"older exponent of $\sigma_f$ at $\theta=0$ and the rates in norm,
see~\cite{Gaposhkin77,Kachurovskii96}. For $\beta<1$, the exponent $1-\beta/2$ is optimal
(Proposition~\ref{prop:smallbeta} with $p_k=1$). Lemma~\ref{lem:dyadic}(a) is also the key to
Lemma~\ref{lem:partition}. We write $\gamma:=\min(\beta,1)/2$, so that
$\rho(n)=n^{1-\gamma}\ell(n)$, with $\ell$ a smooth slowly varying function ($\Lambda_\eta(n)$, times $\log(n+2)$
if $\beta=1$). We set $\rho(0)=0$.

\section{The Fluctuation: a Partition Estimate}\label{sec:fluct}

This section gives, for arbitrary contractions, a uniform estimate of the fluctuation, in the spirit of a
classical tool (see~\cite{Weber00,FS03,DS03,CC06a,CC06b}). Instead of a uniform bound on each block, we control
simultaneously the sums of squares over a whole dyadic partition, which saves a factor $(\log N)^{1/2}$
(Remark~\ref{rem:fluct}).

\subsection{Random trigonometric polynomials over a dyadic partition}

Let $(D_k)_{k\geq0}$ be a non-decreasing sequence of non-negative integers, and $(Y_k)_{k\geq0}$ independent
random trigonometric polynomials such that
\begin{equation}\label{eq:Yk}
  Y_k(\theta)=\sum_{j=0}^{D_k}c_{k,j}\,e(j\theta),\qquad\EE\,Y_k(\theta)=0,\qquad|Y_k(\theta)|\leq2
  \qquad(\theta\in\T),
\end{equation}
where the coefficients $c_{k,j}$ are random variables. Thus $Y_k(\theta)$ is the value at $z=e(\theta)$ of
the polynomial $\sum_{j=0}^{D_k}c_{k,j}z^j$, of degree at most $D_k$: for every $\omega$, the
frequencies of $Y_k$, that is, the indices $j$ with $c_{k,j}\neq0$, lie in $[0,D_k]$. Since they are
non-negative, $T$ can be substituted for $e(\theta)$ (Section~\ref{sec:transfer}); the bound $D_k$ enters
through Bernstein's inequality in the proof of Lemma~\ref{lem:partition}. We set $\vartheta_n:=\log\bigl((n+2)(D_n+2)\bigr)$, a non-decreasing
sequence; if $D_n\leq(n+2)^A$ with $A\geq0$, then $\vartheta_n\leq(A+2)\log(n+2)$.

For a trigonometric polynomial $Y(\theta)=\sum_{j=0}^Dc_je(j\theta)$, we write $Y(T):=\sum_{j=0}^Dc_jT^j$.

\begin{lemma}[Simultaneous control of a dyadic partition]\label{lem:partition}
Let $J\geq0$, $M:=2^J$, $D\geq0$, and let $Y_0,\ldots,Y_{M-1}$ be independent random trigonometric
polynomials with frequencies in $[0,D]$, $\EE\,Y_k(\theta)=0$ and $|Y_k(\theta)|\leq2$. For $0\leq r\leq J$ let
$\mathcal D_r$ be the partition of $[0,M)$ into the $M2^{-r}$ intervals $[i2^r,(i+1)2^r)$, and set
\[
  Y_I:=\sum_{k\in I}Y_k,\qquad V_r(\theta):=\sum_{I\in\mathcal D_r}|Y_I(\theta)|^2 .
\]
Let $\Gamma\geq\max(2,M)$ and $a>0$. There is an event $G$ with $\PP(G^c)\leq C_a\Gamma^{-a}$ such that, on $G$,
\begin{equation}\label{eq:partA}
  \sup_{\theta\in\T}V_r(\theta)\leq C_a\bigl(M+2^r\log((\Gamma+2)(D+2))\bigr),\qquad0\leq r\leq J,
\end{equation}
and, for every contraction $T$ of every space $L^2(\mu)$ and every $f\in L^2(\mu)$,
\begin{equation}\label{eq:partB}
  \Bigl\|\max_{1\leq n\leq M}\Bigl|\sum_{k<n}Y_k(T)f\Bigr|\Bigr\|_2
  \leq C_a\|f\|_2\sqrt M\,\Bigl[J+1+\sqrt{\log((\Gamma+2)(D+2))}\Bigr].
\end{equation}
Here $C_a$ denotes constants depending only on $a$.
\end{lemma}

\begin{proof}
Fix $r$, let $L:=2^r$, $B:=M/L$, and fix $\theta$. For $I\in\mathcal D_r$, the real variables
$\mathrm{Re}\,Y_k(\theta)$, $k\in I$, are independent, centred, with values in $[-2,2]$, and so are the
$\mathrm{Im}\,Y_k(\theta)$. Hoeffding's inequality~\cite{Hoeffding63} gives
$\PP(|\mathrm{Re}\,Y_I(\theta)|>s)\leq2\exp\bigl(-s^2/(8L)\bigr)$ for $s>0$, and the same bound for
$\mathrm{Im}\,Y_I(\theta)$; since $|z|^2\leq2\max(|\mathrm{Re}\,z|,|\mathrm{Im}\,z|)^2$, one has
$\PP(|Y_I(\theta)|^2/L>t)\leq4e^{-t/16}$ for $t>0$, hence
$\EE\exp\bigl(|Y_I(\theta)|^2/(32L)\bigr)\leq1+\int_0^\infty e^s\,4e^{-2s}\,ds=5$. The $Y_I(\theta)$, $I\in\mathcal D_r$, are
independent, so $\EE\exp\bigl(V_r(\theta)/(32L)\bigr)\leq5^B$ and, by Markov's inequality,
\[
  \PP\bigl(V_r(\theta)>32L(B\log5+s)\bigr)\leq e^{-s},\qquad s>0 .
\]
The function $V_r$ is a non-negative trigonometric polynomial with frequencies in $[-D,D]$. Let $\theta_i:=i/M_D$,
$0\leq i<M_D:=\lceil8\pi(D+1)\rceil$; every $\theta\in\T$ is at distance at most $1/(2M_D)$ from some $\theta_i$, and
Bernstein's inequality $\sup_\theta|V_r'(\theta)|\leq2\pi D\sup_\theta V_r(\theta)$ (derivative in $\theta$;
see~\cite{Zygmund}) gives $|V_r(\theta)-V_r(\theta_i)|\leq\frac18\sup V_r$, hence $\sup V_r\leq2\max_iV_r(\theta_i)$.
Let $s:=(a+4)\log((\Gamma+2)(D+2))$. A union bound over the
$M_D\leq8\pi(D+2)$ points and the $J+1\leq \Gamma$ values of $r$ gives an exceptional event of probability at most
$8\pi(D+2)\Gamma\bigl((\Gamma+2)(D+2)\bigr)^{-a-4}\leq8\pi \Gamma^{-a}$. Outside it, since $LB=M$,
$\sup V_r\leq64\bigl(M\log5+(a+4)2^r\log((\Gamma+2)(D+2))\bigr)$, which is~\eqref{eq:partA}.

On $G$, let $T$ and $f$ be given. For an interval $I$, $\|Y_I(T)f\|_2^2\leq\int_\T|Y_I|^2d\sigma_f$ by the spectral
inequality of Section~\ref{sec:setting}, so Lemma~\ref{lem:dyadic}(a), applied to $\zeta_k:=Y_k(T)f$, gives
\[
  \Bigl\|\max_{1\leq n\leq M}\Bigl|\sum_{k<n}Y_k(T)f\Bigr|\Bigr\|_2
  \leq\sum_{r=0}^J\Bigl(\int_\T V_r\,d\sigma_f\Bigr)^{1/2}\leq\|f\|_2\sum_{r=0}^J\sup_\theta V_r(\theta)^{1/2},
\]
and~\eqref{eq:partA}, with $\sum_{r\leq J}2^{r/2}\leq4\sqrt M$, gives~\eqref{eq:partB}.
\end{proof}

\subsection{Transfer to every contraction}\label{sec:transfer}

For $\omega$ fixed, a contraction $T$ of $L^2(\mu)$ and $f\in L^2(\mu)$, we substitute $T$ for $e(\theta)$:
\[
  R_Nf:=\sum_{k<N}Y_k(T)f=\sum_{k<N}\sum_{j=0}^{D_k}c_{k,j}(\omega)\,T^jf .
\]

\begin{theorem}[Fluctuation estimate]\label{th:fluct}
Under~\eqref{eq:Yk}, there is an event $\Omega_0$ with $\PP(\Omega_0)=1$ such that, for every $\omega\in\Omega_0$, every
contraction $T$ of every space $L^2(\mu)$ and every $f\in L^2(\mu)$,
\begin{equation}\label{eq:maxR}
  \Bigl\|\max_{n\leq M}|R_nf|\Bigr\|_2\leq C(\omega)\,\|f\|_2\sqrt M\,\bigl[\log(M+2)+\sqrt{\vartheta_{2M}}\bigr],\qquad M\geq1,
\end{equation}
where $C(\omega)<\infty$ depends neither on $T$ nor on $f$, and, for every $\eta>0$,
\[
  R_Nf=o\Bigl(\sqrt N\,\bigl[\log(N+2)+\sqrt{\vartheta_{2N}}\bigr]\,\Lambda_\eta(N)\Bigr)\quad\mu\text{-almost surely}.
\]
If $D_n\leq(n+2)^A$ with $A\geq0$, this reads $R_Nf=o\bigl(\sqrt N\log N\,\Lambda_\eta(N)\bigr)$.
\end{theorem}

\begin{proof}
For $J\geq1$, apply Lemma~\ref{lem:partition} with $a=1$, $M=\Gamma=2^J$ and $D=D_{2^J}$ to $Y_0,\ldots,Y_{2^J-1}$,
whose frequencies lie in $[0,D_{2^J}]$ since $(D_k)$ is non-decreasing; then $\log((\Gamma+2)(D+2))=\vartheta_{2^J}$. The
corresponding events $G_J$ satisfy $\PP(G_J^c)\leq C2^{-J}$, so, by Beppo Levi's theorem, $\EE\sum_J\mathbf 1_{G_J^c}<\infty$,
and the event $\Omega_0:=\{\sum_J\mathbf 1_{G_J^c}<\infty\}$ has probability one. Fix $\omega\in\Omega_0$ and $J_0(\omega)\geq1$ such
that $\omega\in G_J$ for $J\geq J_0(\omega)$. For $J\geq J_0(\omega)$, \eqref{eq:partB} gives, for every $(T,f)$,
$\|\max_{n\leq2^J}|R_nf|\|_2\leq C\|f\|_2\,2^{J/2}[J+1+\sqrt{\vartheta_{2^J}}]$. For $J<J_0(\omega)$, since
$\|Y_k(T)f\|_2^2\leq\int_\T|Y_k|^2d\sigma_f\leq4\|f\|_2^2$, one has
$\|\max_{n\leq2^J}|R_nf|\|_2\leq\sum_{k<2^J}\|Y_k(T)f\|_2\leq2^{J_0(\omega)+1}\|f\|_2$. Hence, for every $J\geq0$,
\[
  \Bigl\|\max_{n\leq2^J}|R_nf|\Bigr\|_2\leq C(\omega)\,\|f\|_2\,2^{J/2}\bigl[J+1+\sqrt{\vartheta_{2^J}}\bigr].
\]
If $2^{J-1}<M\leq2^J$, then $2^J<2M$, $J+1\leq C\log(M+2)$ and $\vartheta_{2^J}\leq\vartheta_{2M}$, which
gives~\eqref{eq:maxR}. For fixed $(T,f)$, $f\neq0$, and $\eta$, Lemma~\ref{lem:dyadic}(b), with
$c_J:=C(\omega)\|f\|_2\,2^{J/2}[J+1+\sqrt{\vartheta_{2^J}}]$, gives $R_Nf=o\bigl(c_{j_N}\sqrt{w_{j_N}}\bigr)$ almost surely. Since
$2^{j_N}<2N$, $j_N+1\leq C\log(N+2)$, $\vartheta_{2^{j_N}}\leq\vartheta_{2N}$ and $\sqrt{w_{j_N}}\leq C\Lambda_\eta(N)$, this gives
the claim.
\end{proof}

\begin{remark}\label{rem:fluct}
Only $\sigma_f(\T)=\|f\|_2^2$ enters, so the fluctuation requires no assumption on $f$, and $\Omega_0$ depends
neither on $T$ nor on $f$; for $\omega\in\Omega_0$ fixed, only the $\mu$-null set depends on $(\omega,T,f)$ and on
$\eta$, and taking $\eta=1/m$, $m\geq1$, a countable union gives one $\mu$-null set for all $\eta>0$. The classical
route bounds $\sup_\theta|\sum_{m\leq k<n}Y_k(\theta)|$ by $C\sqrt{(n-m)\vartheta_n}$ for all blocks at once, by the
inequalities of Hoeffding and Bernstein and a union bound, transfers this bound to
$\|\sum_{m\leq k<n}Y_k(T)f\|_2$, and applies the maximal inequality of M\'oricz~\cite{Moricz76}; it gives
$R_Nf=o\bigl(\sqrt{N\vartheta_{2N}}\log N\,\Lambda_\eta(N)\bigr)$, a factor $(\log N)^{1/2}$ more when $D_n\leq(n+2)^A$. In
Lemma~\ref{lem:partition}, the factors $\sqrt{\vartheta_N}$ and $\log N$ add up instead of multiplying. The lemma
is not variance-sensitive; for Bernoulli selections, a variance-sensitive control is given in
Theorem~\ref{th:fluctI}.
\end{remark}

\section{Model I: Bernoulli Selections}\label{sec:modelI}

Let $(X_k)_{k\geq0}$ be independent with $\PP(X_k=1)=p_k=1-\PP(X_k=0)$, and set
\[
  P_N:=\sum_{k<N}p_k,\qquad A_N:=\{k<N:X_k=1\},\qquad
  B_Nf:=\frac1{|A_N|}\sum_{k<N}X_kT^kf\quad (|A_N|>0).
\]
Here $|A_N|=\sum_{k<N}X_k$. If $(a_n)_{n\ge1}$ enumerates $\{k:X_k=1\}$, then $\frac1n\sum_{i\leq n}T^{a_i}f=B_{a_n+1}f$. We decompose
\[
  \sum_{k<N}X_kT^kf=W_N+R_Nf,\qquad W_N:=\sum_{k<N}p_kT^kf,\qquad R_Nf:=\sum_{k<N}(X_k-p_k)T^kf.
\]
This is the setting of \cite[Example~6]{DS20} when $p_k=1/\log k$ for $k\geq3$. A sufficient growth condition used in Theorem~\ref{th:modelI} is
\begin{equation*}\label{eq:CI}
  P_N\geq(\log N)^b\qquad\text{for some }b>1\text{ and all }N\text{ large}.
  \tag{$\mathrm C_I$}
\end{equation*}

\begin{lemma}\label{lem:AN}
If $P_N\to\infty$, then $|A_N|\sim P_N$ almost surely.
\end{lemma}

\begin{proof}
After removing the first indices, we may assume $P_N>0$. Then
\[
  \sum_N\frac{\operatorname{Var}(X_N)}{P_{N+1}^{\,2}}\leq\sum_N\frac{p_N}{P_{N+1}^{\,2}}
  \leq\sum_N\int_{P_N}^{P_{N+1}}\frac{dx}{x^2}<\infty,
\]
so $\sum_N(X_N-p_N)/P_{N+1}$ converges almost surely by Kolmogorov's criterion, and Kronecker's lemma
gives $|A_N|-P_N=o(P_N)$.
\end{proof}

\subsection{The fluctuation at the scale \texorpdfstring{$\sqrt{P_N}$}{sqrt(P\_N)}}

The polynomials $Y_k(\theta)=(X_k-p_k)e(k\theta)$ satisfy~\eqref{eq:Yk} with $D_n=n$, so Theorem~\ref{th:fluct} gives
$R_Nf=o\bigl(\sqrt N\log N\,\Lambda_\eta(N)\bigr)$. This estimate ignores the variance $p_k(1-p_k)$ of the selectors.
For the Cram\'er model, \cite[Example~6]{DS20} gives $o\bigl(\sqrt N(\log N)^H\bigr)$ for $H>2$.
Lemma~\ref{lem:partition}, combined with symmetrisation, gives an estimate at the scale $\sqrt{P_N}$.

\begin{theorem}[Fluctuation at the scale $\sqrt{P_N}$]\label{th:fluctI}
Assume $P_N\to\infty$, and let $\Phi_N:=\sqrt{P_N}\bigl[\log(P_N+2)+\sqrt{\log(N+2)}\bigr]$. There is an event $\Omega_1$ with $\PP(\Omega_1)=1$ such
that, for every $\omega\in\Omega_1$, every contraction $T$ of every space $L^2(\mu)$, every $f\in L^2(\mu)$ and
every $\eta>0$,
\[
  R_Nf=o\bigl(\Phi_N\,\Lambda_\eta(\Phi_N)\bigr)\quad\mu\text{-almost surely}.
\]
\end{theorem}

\begin{proof}
Throughout the proof, $C$ denotes absolute constants, and $M\geq2$ is an integer.

\emph{Symmetrisation.} Let $(X'_k)$ be an independent copy of $(X_k)$, defined on a probability space
$(\Omega',\PP')$, and $\EE'$ the expectation in $(X'_k)$. Set $\varepsilon_k:=X_k-X'_k\in\{-1,0,1\}$,
$\mathcal S_M:=\{k<M:\varepsilon_k\neq0\}$ and $m:=|\mathcal S_M|$. The pairs $(X_k,X'_k)$ are independent, and
$\PP\otimes\PP'(\varepsilon_k=1)=\PP\otimes\PP'(\varepsilon_k=-1)=p_k(1-p_k)$; hence, conditionally on $\mathcal S_M$, the
signs $\varepsilon_k$, $k\in\mathcal S_M$, are independent Rademacher variables.

\emph{The event $E_M$.} Write $\mathcal S_M=\{k_1<\cdots<k_m\}$, and let $M'$ be the smallest power of $2$ with
$M'\geq\max(m,1)$, so that $M'\leq2M$, and $M'\leq2m$ if $m\geq1$. Conditionally on $\mathcal S_M$, the polynomials
$\varepsilon_{k_i}e(k_i\theta)$, $1\leq i\leq m$, completed by $M'-m$ zeros, are independent, centred, bounded by $1$,
with frequencies in $[0,M]$. Lemma~\ref{lem:partition}, applied to them with $a=6$, $\Gamma=2M$ and $D=M$, gives an
event $G_M$ with $\PP\otimes\PP'(G_M^c)\leq CM^{-6}$ such that, on $G_M$, for every contraction $T$ and every $f$,
\begin{equation}\label{eq:sym}
  \Bigl\|\max_{n\leq M}\Bigl|\sum_{k<n}\varepsilon_kT^kf\Bigr|\Bigr\|_2\leq C\|f\|_2\sqrt m\,
  \bigl[\log(m+2)+\sqrt{\log(M+2)}\bigr].
\end{equation}
Indeed, each $\sum_{k<n}\varepsilon_kT^kf$ is a partial sum $\sum_{i\leq i'}\varepsilon_{k_i}T^{k_i}f$, so~\eqref{eq:partB}
applies, with $\sqrt{M'}\leq\sqrt{2m}$ and $\log_2M'+1\leq C\log(m+2)$; for $m=0$ both sides vanish. Let also
$F_M:=\{|A'_M|>3P_M+10\log(M+2)\}$, with $|A'_M|:=\sum_{k<M}X'_k$. Since
$\EE'\exp(|A'_M|)=\prod_{k<M}(1+(e-1)p_k)\leq\exp(2P_M)$, Markov's inequality gives $\PP'(F_M)\leq(M+2)^{-10}$. Set
$E_M:=G_M^c\cup F_M$, so that $\PP\otimes\PP'(E_M)\leq CM^{-6}$. The event $E_M$ only depends on $(X_k,X'_k)_{k<M}$,
and neither on $T$ nor on $f$.

\emph{The event $\Omega_1$.} Let $\pi_M:=\PP'(E_M\mid X)$, a function of $(X_k)$. Since
$\EE\,\pi_M=\PP\otimes\PP'(E_M)$, Markov's inequality gives $\PP(\pi_M>M^{-2})\leq CM^{-4}$, and, by Beppo Levi's
theorem, $\EE\sum_{M\geq2}\mathbf 1_{\{\pi_M>M^{-2}\}}<\infty$. Let $\Omega_1$ be the event on which $\pi_M\leq M^{-2}$ and
$|A_M|\leq2P_M$ for every $M$ large enough. By the above and Lemma~\ref{lem:AN}, $\PP(\Omega_1)=1$, and
$\Omega_1$ depends neither on $T$ nor on $f$.

\emph{Desymmetrisation.} Fix $\omega\in\Omega_1$, an integer $M$ large enough, a contraction $T$ and $f$, and let
$F:=\max_{n\leq M}|\sum_{k<n}\varepsilon_kT^kf|$, a function of $(X'_k)$ and of the point of the space of $\mu$. Since
$\EE'(\varepsilon_k\mid X)=X_k-p_k$, one has $R_nf=\EE'\bigl(\sum_{k<n}\varepsilon_kT^kf\bigm|X\bigr)$, hence
$\max_{n\leq M}|R_nf|\leq\EE'(F\mid X)$ and, by Minkowski's integral inequality,
$\|\max_{n\leq M}|R_nf|\|_2\leq\EE'\bigl(\|F\|_2\bigm|X\bigr)$. We split this expectation according to $E_M$.
On $E_M$, $\|F\|_2\leq\sum_{k<M}\|T^kf\|_2\leq M\|f\|_2$, so this part contributes at most
$M\pi_M\|f\|_2\leq M^{-1}\|f\|_2$. Outside $E_M$, \eqref{eq:sym} holds and
$m\leq|A_M|+|A'_M|\leq5P_M+10\log(M+2)$, so that $\log(m+2)\leq C\bigl[\log(P_M+2)+\sqrt{\log(M+2)}\bigr]$; moreover
$\PP'(X'_k\neq X_k)=X_k(1-p_k)+(1-X_k)p_k\leq X_k+p_k$, hence
$\EE'(\sqrt m\mid X)\leq\EE'(m\mid X)^{1/2}\leq(|A_M|+P_M)^{1/2}\leq\sqrt{3P_M}$. Altogether, for every contraction
$T$ and every $f$,
\[
  \Bigl\|\max_{n\leq M}|R_nf|\Bigr\|_2\leq C\|f\|_2\,\Phi_M+M^{-1}\|f\|_2 .
\]

\emph{Summation along the levels of $\Phi$.} Fix $T$, $f$ and $\eta$, and let $w_j=(j+2)(\log(j+2))^{1+\eta}$. The
sequence $(\Phi_N)$ is non-decreasing and tends to infinity. For $j$ large, let $m_j:=\max\{M:\Phi_M<2^{j+1}\}$; then
$m_j\to\infty$, and the previous bound gives $\|\max_{n\leq m_j}|R_nf|\|_2\leq C\,2^j\|f\|_2$ for $j$ large. Hence
$\sum_j\|\max_{n\leq m_j}|R_nf|\|_2^2/(4^jw_j)<\infty$, and, by Beppo Levi's theorem,
$\max_{n\leq m_j}|R_nf|=o\bigl(2^j\sqrt{w_j}\bigr)$ $\mu$-almost surely. If $2^j\leq\Phi_N<2^{j+1}$, then $N\leq m_j$, $2^j\leq\Phi_N$
and $\sqrt{w_j}\leq C\Lambda_\eta(\Phi_N)$, which gives the claim; the levels $j$ which contain no $\Phi_N$ play no role.
\end{proof}

\begin{remark}\label{rem:CL}
Since $P_N\leq N$, one always has $\Phi_N\leq C\sqrt{P_N}\log N$ and $\Phi_N\leq CN$, hence
$\Lambda_\eta(\Phi_N)\leq C\Lambda_\eta(N)$, so that $R_Nf=o\bigl(\sqrt{P_N}\log N\,\Lambda_\eta(N)\bigr)$. When
$\log P_N\asymp\log N$, as for $p_k=(k+1)^{-\alpha}$, $0\le\alpha<1$, and for the Cram\'er model, this simpler form loses
no logarithmic factor. This improves on Theorem~\ref{th:fluct} as soon as $P_N=o(N)$: for
$p_k=(k+1)^{-\alpha}$, the fluctuation of the averages is $o\bigl(N^{-(1-\alpha)/2}\log N\,\Lambda_\eta(N)\bigr)$ instead of
$o\bigl(N^{\alpha-1/2}\log N\,\Lambda_\eta(N)\bigr)$. The scale $\sqrt{P_N}$ also follows from
Cohen and Lin~\cite[Theorem~4.2]{CL05}. For $k$ large enough that $P_{k+1}>e^e$, take
$\xi_k=(X_k-p_k)/b_k$ with $b_k=\sqrt{P_{k+1}}(\log(k+2))^2(\log\log(k+3))^{(1+\eta)/2}$ and set
$\xi_k=0$ for the earlier indices. Their condition~(21) follows from
\[
  \sum_k\EE|\xi_k|^2(\log(k+2))^3
  \leq\sum_{k:P_{k+1}>e^e}\frac{p_k}{P_{k+1}\log P_{k+1}(\log\log P_{k+1})^{1+\eta}}<\infty
\]
by integral comparison. Kronecker's lemma then gives
$R_Nf=o\bigl(\sqrt{P_N}(\log N)^{3/2}\Lambda_\eta(N)\bigr)$ universally. Theorem~\ref{th:fluctI}
saves a factor of at least $(\log N)^{1/2}$ in this estimate.
\end{remark}

\subsection{The expectation}

\begin{proposition}\label{prop:WI}
Let $(p_k)$ be non-increasing with $P_N\to\infty$, and let $f$ satisfy~\eqref{eq:Hbeta} with $Pf=0$. Then, $\mu$-almost
surely,
\[
  \frac{W_N}{P_N}=o\Biggl(\frac{\sum_{n<N}p_n\,\Delta\rho(n)}{P_N}\Biggr)+O\Bigl(\frac1{P_N}\Bigr),
  \qquad\Delta\rho(n):=\rho(n+1)-\rho(n).
\]
The weighted mean of $\Delta\rho(n)$ tends to zero because $\Delta\rho(n)\asymp n^{-\gamma}\ell(n)\to0$
and $P_N\to\infty$. Hence $W_N/P_N\to0$.
\end{proposition}

\begin{proof}
With $S_0=0$ and $T^kf=S_{k+1}-S_k$, Abel's summation gives
$W_N=p_{N-1}S_N+\sum_{n=1}^{N-1}(p_{n-1}-p_n)S_n$. Write $|S_n|=\varepsilon_n\rho(n)$ with $\varepsilon_n\to0$
(Proposition~\ref{prop:ES}). The weights are non-negative and
\[
  \Gamma_N:=p_{N-1}\rho(N)+\sum_{n=1}^{N-1}(p_{n-1}-p_n)\rho(n)=p_0\rho(1)+\sum_{n=1}^{N-1}p_n\,\Delta\rho(n).
\]
By Toeplitz's lemma, $W_N=o(\Gamma_N)$ if $\Gamma_N\to\infty$, and $W_N=O(1)$ otherwise.
\end{proof}

\begin{remark}[Non-monotone $p_k$]
Without monotonicity, the same proof gives $W_N=o(\Gamma_N)+O(1)$ with
$\Gamma_N=p_{N-1}\rho(N)+\sum_{1\leq n<N}|p_{n-1}-p_n|\rho(n)$. Hence $W_N/P_N\to0$ provided
$P_N\to\infty$ and $\Gamma_N=O(P_N)$.
\end{remark}

\begin{remark}[Coboundaries]\label{rem:coboundI}
Suppose $Pf=0$. If $\beta>2$, then $\int_\T|1-e(\theta)|^{-2}d\nu(\theta)<\infty$, hence
$\sup_N\|S_N\|_2^2\leq4\int_\T|1-e(\theta)|^{-2}d\nu(\theta)<\infty$, and a
weak cluster point $g$ of $\frac1N\sum_{n\leq N}S_n$ satisfies $f=(I-T)g$. Abel's summation applied to
$g$ gives
\[
  W_N=p_0g-p_{N-1}T^Ng-\sum_{k=1}^{N-1}(p_{k-1}-p_k)T^kg .
\]
If $(p_k)$ is non-increasing, the series $\sum_{k\geq1}(p_{k-1}-p_k)|T^kg|$ converges $\mu$-almost
everywhere, since by Beppo Levi's theorem and Minkowski's inequality
\[
  \Bigl\|\sum_{k\geq1}(p_{k-1}-p_k)|T^kg|\Bigr\|_2\leq\sum_{k\geq1}(p_{k-1}-p_k)\|g\|_2\leq p_0\|g\|_2 ;
\]
so the last sum is $O(1)$. Moreover $\sum_N\|T^Ng\|_2^2/(N\,\Lambda_\eta(N)^2)\leq\|g\|_2^2\sum_N1/(N\,\Lambda_\eta(N)^2)<\infty$
gives $T^Ng=o\bigl(N^{1/2}\Lambda_\eta(N)\bigr)$ a.e. Hence
\[
  \frac{W_N}{P_N}=O\Bigl(\frac1{P_N}\Bigr)+o\Bigl(\frac{p_{N-1}\sqrt N\,\Lambda_\eta(N)}{P_N}\Bigr).
\]
\end{remark}

\subsection{Main result for Model I}

\begin{theorem}\label{th:modelI}
Let $(p_k)$ be non-increasing with $P_N\to\infty$, and let $\Phi_N$ be as in Theorem~\ref{th:fluctI}. There is an
event $\Omega_{\mathrm I}$ with $\PP(\Omega_{\mathrm I})=1$ such that, for every $\omega\in\Omega_{\mathrm I}$, every contraction $T$
of every space $L^2(\mu)$, every $f$ satisfying~\eqref{eq:Hbeta} and every $\eta>0$, $\mu$-almost surely,
\[
  B_Nf-Pf=o\Biggl(\frac{\sum_{n<N}p_n\,\Delta\rho(n)}{P_N}+\frac{\Phi_N\,\Lambda_\eta(\Phi_N)}{P_N}\Biggr).
\]
Under~\eqref{eq:CI}, the right-hand side tends to $0$. Its second term is always
$O\bigl(\log N\,\Lambda_\eta(N)/\sqrt{P_N}\bigr)$ (Remark~\ref{rem:CL}).
\end{theorem}

\begin{proof}
Combine Theorem~\ref{th:fluctI}, Proposition~\ref{prop:WI} and Lemma~\ref{lem:AN}; $\Omega_{\mathrm I}$ is the intersection
of $\Omega_1$ and of the event of Lemma~\ref{lem:AN}. The term $O(1/P_N)$ of Proposition~\ref{prop:WI} is absorbed by
the second term, since $\Phi_N\geq\sqrt{P_N}\to\infty$, and the first term tends to $0$ by
Proposition~\ref{prop:WI}. Under~\eqref{eq:CI}, $\sqrt{\log(N+2)}\leq CP_N^{1/(2b)}$ and $\Phi_N\leq CP_N$, so that
$\Phi_N\Lambda_\eta(\Phi_N)/P_N\leq C\bigl(P_N^{-1/2}\log(P_N+2)+P_N^{-(b-1)/(2b)}\bigr)\Lambda_\eta(P_N)\to0$. The last claim
is Remark~\ref{rem:CL}.
\end{proof}

For instance, if $P_N\asymp(\log N)^b$ with $b>1$, the fluctuation term is
\[
  o\bigl((\log N)^{(1-b)/2}(\log\log N)^{1/2}(\log\log\log N)^{(1+\eta)/2}\bigr).
\]

\begin{corollary}[Power densities]\label{cor:power}
Let $p_k=(k+1)^{-\alpha}$ with $0\leq\alpha<1$. Then, universally in the above sense, if $\alpha+\gamma<1$,
\[
  B_Nf-Pf=o\Bigl(N^{-\gamma}\ell(N)+N^{-(1-\alpha)/2}\log N\,\Lambda_\eta(N)\Bigr).
\]
Since $|A_N|\sim N^{1-\alpha}/(1-\alpha)$, for every $\eta'>0$ the averages along $(a_n)$ satisfy
\[
  \frac1n\sum_{i\leq n}T^{a_i}f-Pf=o\bigl(n^{-r+\eta'}\bigr),\qquad r=\min\Bigl(\frac\gamma{1-\alpha},\,\frac12\Bigr).
\]
Since $\gamma=\min(\beta,1)/2$ and $1-\alpha\leq1$, one has $r=\frac12$ if and only if $\beta\geq1-\alpha$. The
threshold $\alpha+\gamma=1$ only concerns the Abel sum of the expectation. If $0<\alpha<1$ and $\beta\geq1-\alpha$, the
centred averages $\frac1n\sum_{i\le n}T^{a_i}f-Pf$ are even $o\bigl(n^{-1/2}\log n\,\Lambda_\eta(n)\bigr)$.
\end{corollary}

\begin{proof}
Here $P_N\sim N^{1-\alpha}/(1-\alpha)$, so~\eqref{eq:CI} holds. If $\alpha+\gamma<1$, then
$\sum_{n<N}p_n\Delta\rho(n)\asymp\sum_{n<N}n^{-\alpha-\gamma}\ell(n)\asymp N^{1-\alpha-\gamma}\ell(N)$. If
$\alpha+\gamma\geq1$, this sum is $O\bigl((\log N)^c\bigr)$ for some $c$, so the expectation term is
$O\bigl(N^{\alpha-1}(\log N)^c\bigr)=O\bigl(n^{-1}(\log n)^c\bigr)$, while $\gamma/(1-\alpha)\geq1$ and $r=\frac12$. In
both cases, $N^{-\gamma}=O(n^{-\gamma/(1-\alpha)})$ and $N^{-(1-\alpha)/2}=O(n^{-1/2})$. For the last claim,
$\beta\geq1-\alpha$ gives $\gamma/(1-\alpha)\geq\frac12$, $\ell(N)\leq C\log N\,\Lambda_\eta(N)$ and $\log N\asymp\log n$.
\end{proof}

\begin{example}[Cram\'er's model of the primes]\label{ex:cramer}
Let $p_k=1/\log k$ for $k\geq3$ (and $p_0=p_1=p_2=1$). Then $P_N\sim\mathrm{li}(N)\sim N/\log N$,
\eqref{eq:CI} holds, and $a_n\sim n\log n$ almost surely. Apply the decomposition to $g=f-Pf$, with $W_N:=\sum_{k<N}p_kT^kg$.
Since $p_n\sim1/\log n$ and $\Delta\rho(n)\asymp n^{-\gamma}\ell(n)$, one has
$\sum_{n<N}p_n\Delta\rho(n)\asymp N^{1-\gamma}\ell(N)/\log N$, and Proposition~\ref{prop:WI} gives $W_N/P_N=o(N^{-\gamma}\ell(N))$; the
term $O(1/P_N)=O(\log N/N)$ is smaller.
By Theorem~\ref{th:fluctI} and Remark~\ref{rem:CL}, the fluctuation is $o\bigl(P_N^{-1/2}\log N\,\Lambda_\eta(N)\bigr)$, that is,
$o\bigl(N^{-1/2}(\log N)^{3/2}\Lambda_\eta(N)\bigr)$. This is the
model of \cite[Example~6]{DS20}, with explicit rates. In the table below, the bound in $N$ is the bound on $B_Nf-Pf$, where $N$ is the length
of the scanned interval $[0,N)$; the bound in $n$, the number of selected terms, is obtained by substituting
$N=a_n+1$, since $\frac1n\sum_{i\leq n}T^{a_i}f=B_{a_n+1}f$ and $a_n\sim n\log n$, so that $N\asymp n\log n$
and $\log N\sim\log n$. Hence, universally in $\omega$, for every contraction $T$
and every $f$ satisfying~\eqref{eq:Hbeta}, $\frac1n\sum_{i\leq n}T^{a_i}f-Pf$ is:

\begin{center}
\renewcommand{\arraystretch}{1.3}
\setlength{\tabcolsep}{4pt}
\begin{tabular}{lccc}
\toprule
$\beta$ & dominant part & bound in $N$ & bound in $n$ (number of terms) \\
\midrule
$0<\beta<1$ & expectation & $o\bigl(N^{-\beta/2}\Lambda_\eta(N)\bigr)$ & $o\bigl(n^{-\beta/2}(\log n)^{-\beta/2}\Lambda_\eta(n)\bigr)$ \\
$\beta\geq1$ & fluctuation & $o\bigl(N^{-1/2}(\log N)^{3/2}\Lambda_\eta(N)\bigr)$ & $o\bigl(n^{-1/2}\log n\,\Lambda_\eta(n)\bigr)$ \\
\bottomrule
\end{tabular}
\end{center}

\noindent For $\beta<1$ the Cram\'er sequence does as well as the full sequence of integers, up to
logarithms. For $\beta\geq1$, the expectation is
$o\bigl(N^{-1/2}\log N\,\Lambda_\eta(N)\bigr)$, and the fluctuation dominates. The first row is optimal up to the factor $\Lambda_\eta(n)$, by
Proposition~\ref{prop:smallbeta}.
\end{example}

\begin{remark}[Cram\'er's model and the primes]\label{rem:primes}
Condition~\eqref{eq:Hbeta} only concerns a neighbourhood of $\theta=0$ and allows atoms of $\sigma_f$ at
rational points $\theta\neq0$, for instance at $\theta=1/2$, that is, an eigenvalue $-1$. For the Cram\'er model the fluctuation is small uniformly on
the circle and, under~\eqref{eq:Hbeta}, the limit is $Pf$, as for the full sequence. For the primes this fails:
$\sum_{p\leq N}(-1)^p=-\pi(N)+2$, and more generally rational frequencies can contribute non-zero
main terms to prime averages~\cite[Section~9]{Bourgain89}. This is the known defect of Cram\'er's model on congruence classes,
corrected in Granville's refinement~\cite{Granville95}.
\end{remark}

\subsection{The selection noise}

The rates of Theorem~\ref{th:modelI} are upper bounds. The following proposition gives a lower bound for
every universal statement, that is, one valid for every contraction $T$ and every $f$
satisfying~\eqref{eq:Hbeta}: such a statement cannot give a rate better than $P_N^{-1/2}$, up to a factor
$(\log\log P_N)^{1/2}$, even for a coboundary $f$ satisfying~\eqref{eq:Hbeta} for every $\beta>0$.

\begin{proposition}[Lower bound: selection noise]\label{prop:barrierI}
Let $(p_k)$ be non-increasing with $p_k\to0$ and $\sum p_k=\infty$. Let $T=-I$ on some $L^2(\mu)$ and
$f\neq0$. Then $\sigma_f=\|f\|_2^2\delta_{1/2}$ satisfies~\eqref{eq:Hbeta} for every $\beta>0$, $f=(I-T)(f/2)$ is
a coboundary, and for almost every $\omega$,
\[
  \limsup_{N\to\infty}\sqrt{\frac{P_N}{2\log\log P_N}}\,|B_Nf|=|f|\qquad\mu\text{-almost everywhere}.
\]
\end{proposition}

\begin{proof}
Here $B_Nf=|A_N|^{-1}\bigl(\sum_{k<N}p_k(-1)^k+\sum_{k<N}(X_k-p_k)(-1)^k\bigr)f$. The first sum is alternating
with non-increasing terms, hence bounded by $p_0$. The second is a sum of independent, centred,
bounded variables with variance $s_N^2=\sum_{k<N}p_k(1-p_k)\sim P_N$, and Kolmogorov's law of the
iterated logarithm~\cite{Kolmogorov29} gives
$\limsup|\sum_{k<N}(X_k-p_k)(-1)^k|/\sqrt{2s_N^2\log\log s_N^2}=1$ almost surely. Finally $|A_N|\sim P_N$ by
Lemma~\ref{lem:AN}, which only requires $P_N\to\infty$.
\end{proof}

The obstruction comes from the selection noise alone: a single fixed operator suffices. In terms of
the number of selected terms it is at the scale $\sqrt{\log\log n/n}$. Hence the power $n^{-1/2}$
reached in the Cram\'er model (Example~\ref{ex:cramer}, $\beta\geq1$) is optimal up to logarithmic
factors. The same holds for $p_k=(k+1)^{-\alpha}$, $0<\alpha<1$: for $\beta\geq1-\alpha$, Corollary~\ref{cor:power}
gives $r=\frac12$, and Proposition~\ref{prop:barrierI} applies since $p_k\to0$. (For $\alpha=0$, that is
$p_k=1$, there is no selection noise, and this optimality statement does not apply.) This relies on the control of the fluctuation at the scale $\sqrt{P_N}$
(Theorem~\ref{th:fluctI}); with Theorem~\ref{th:fluct} alone, one would only get the exponent
$(1/2-\alpha)/(1-\alpha)$ for $\alpha<1/2$.

\subsection{A lower bound when the expectation dominates}

The barrier of Proposition~\ref{prop:barrierI} concerns the selection noise. When the expectation dominates, that is, for $\beta<1-\alpha$ if $p_k=(k+1)^{-\alpha}$ and for $\beta<1$ in the
Cram\'er model, the following rotation of a compact group shows that its rate cannot be improved.

\begin{lemma}[A rotation of a compact group]\label{lem:kronecker}
Let $\beta>0$, $Q_i:=4^i$ for $i\geq1$, $X:=\T^{\mathbb N^*}$ with its Haar measure $\mu$,
$\tau(x):=(x_i+1/Q_i)_{i\geq1}$, $T$ the Koopman operator of $\tau$, and $f(x):=\sum_{i\geq1}Q_i^{-\beta/2}e(x_i)$.
Then $f$ is bounded, $Pf=0$ (although $\tau$ is not ergodic), $\sigma_f=\sum_{i\geq1}Q_i^{-\beta}\delta_{1/Q_i}$ satisfies~\eqref{eq:Hbeta}, but not $(\mathrm H_{\beta_1})$ for
$\beta_1>\beta$, and for
every finitely supported sequence $(z_n)_{n\geq0}$ of complex numbers, $Z:=\sum_nz_nT^nf$ satisfies
\[
  \|Z\|_2^2=\sum_{i\geq1}Q_i^{-\beta}\Bigl|\sum_nz_n\,e(n/Q_i)\Bigr|^2,\qquad
  \mu\bigl(|Z|\geq\|Z\|_2/\sqrt2\bigr)\geq\frac18 .
\]
\end{lemma}

\begin{proof}
One has $T^nf(x)=\sum_iQ_i^{-\beta/2}e(n/Q_i)e(x_i)$, so $Z=\sum_ic_ie(x_i)$ with
$c_i:=Q_i^{-\beta/2}\sum_nz_ne(n/Q_i)$ and $\sum_i|c_i|<\infty$. The characters $e(x_i)$ are orthonormal, which
gives $\|Z\|_2^2$ and, with $z_n=\mathbf 1_{\{n=h\}}$, $\langle T^hf,f\rangle=\sum_iQ_i^{-\beta}e(h/Q_i)$, that is, the
value of $\sigma_f$. Since $T$ is unitary, $\|Pf\|_2^2=\sigma_f(\{0\})=0$. For $0<\delta\leq\frac12$, the $Q_i\geq1/\delta$ form
a geometric sequence of ratio $4$ whose first term is at least $1/\delta$, so
$\sigma_f(\{|\theta|\leq\delta\})=\sum_{Q_i\geq1/\delta}Q_i^{-\beta}\leq\delta^\beta/(1-4^{-\beta})$. Conversely,
$\sigma_f(\{|\theta|\leq1/Q_j\})\geq Q_j^{-\beta}$, which is not $O(Q_j^{-\beta_1})$ for $\beta_1>\beta$.
In fact, every spectral majorant $\nu$ of this unitary pair satisfies $\nu(\{1/Q_j\})\ge Q_j^{-\beta}$.
Apply the majorant inequality to $p_L(z)=L^{-1}\sum_{k<L}e(-k/Q_j)z^k$ and let $L\to\infty$ by dominated convergence.
Since the coordinates $x_i$ are independent and uniform, $\int e(x_i+x_j-x_k-x_l)\,d\mu=1$ if $\{i,j\}=\{k,l\}$ as multisets, and $0$
otherwise, hence $\int|Z|^4d\mu=2\bigl(\sum_i|c_i|^2\bigr)^2-\sum_i|c_i|^4\leq2\|Z\|_2^4$. For $\|Z\|_2>0$, the Paley--Zygmund inequality
applied to $|Z|^2$ gives $\mu(|Z|^2\geq\frac12\|Z\|_2^2)\geq\frac14\|Z\|_2^4/\int|Z|^4d\mu\geq\frac18$.
For $Z=0$ the probability is one.
\end{proof}

\begin{proposition}[Lower bound: expectation]\label{prop:smallbeta}
Let $\beta>0$, let $(T,f)$ be the rotation of Lemma~\ref{lem:kronecker} associated with $\beta$, so
that $f$ satisfies~\eqref{eq:Hbeta} and no stronger H\"older condition, let $(p_k)$ be arbitrary, and let $\omega$ be such that
$A_N\neq\emptyset$ for $N\geq N_\omega$. Then, with $N_j:=4^{j-1}$,
\[
  \mu\Bigl(|B_{N_j}f|\geq\tfrac12(4N_j)^{-\beta/2}\Bigr)\geq\frac18\qquad\text{for every $j$ with }N_j\geq N_\omega .
\]
In particular, $N^{\beta/2}B_Nf$ does not converge to $0$ in measure, and $B_Nf$ is not $o(N^{-\beta/2})$
$\mu$-almost everywhere.
\end{proposition}

\begin{proof}
One has $B_{N_j}f=\sum_{k<N_j}z_kT^kf$ with $z_k:=X_k/|A_{N_j}|$. The coefficient of $e(x_j)$ is
$Q_j^{-\beta/2}|A_{N_j}|^{-1}\sum_{k<N_j,\,X_k=1}e(k/Q_j)$. For $0\leq k<N_j=Q_j/4$, one has
$\mathrm{Re}\,e(k/Q_j-1/8)\geq\cos(\pi/4)$, so this coefficient has modulus at least $Q_j^{-\beta/2}/\sqrt2$, and
$\|B_{N_j}f\|_2\geq Q_j^{-\beta/2}/\sqrt2$ by Lemma~\ref{lem:kronecker}. The lemma then gives the inequality,
since $Q_j=4N_j$; hence $N_j^{\beta/2}B_{N_j}f$ does not tend to $0$ in measure.
\end{proof}

The bound holds for every $\beta>0$, but it is informative only when it is larger than the order $n^{-1/2}$
of the fluctuation, $n$ being the number of terms, that is, when the expectation dominates: $\beta<1-\alpha$ for
$p_k=(k+1)^{-\alpha}$, including $p_k=1$ ($\alpha=0$), and $\beta<1$ for the Cram\'er model.
Since $B_{N_j}f=|A_{N_j}|^{-1}\sum_{i\leq|A_{N_j}|}T^{a_i}f$ with $|A_{N_j}|\sim P_{N_j}$, this lower bound matches the
upper bounds when the expectation dominates. For $p_k=(k+1)^{-\alpha}$ and $\beta<1-\alpha$, one has
$N^{-\beta/2}\asymp n^{-\beta/(2(1-\alpha))}$, so the exponent $r=\beta/(2(1-\alpha))$ of
Corollary~\ref{cor:power} is optimal; for the Cram\'er model and $\beta<1$, $N\asymp n\log n$ and the first row of
the table of Example~\ref{ex:cramer} is optimal up to $\Lambda_\eta(n)$. For $p_k=1$, it shows that the exponent
$1-\beta/2$ of Proposition~\ref{prop:ES} is optimal for $\beta<1$. Unlike Proposition~\ref{prop:barrierI}, this
obstruction comes from the expectation and holds for every realisation.

\section{Model II: Window Perturbations of a Deterministic Sequence}\label{sec:modelII}

Let $(u_k)_{k\geq0}$ be strictly increasing non-negative integers with $u_k\leq(k+2)^A$ for some $A$, and
$0\leq l_k<u_{k+1}-u_k$, $L_k:=l_k+1$, the number of points of the $k$-th window. Let $(n_k)$ be independent, $n_k$
uniform on $\{u_k,\ldots,u_k+l_k\}$, and $A_Nf:=\frac1N\sum_{k<N}T^{n_k}f$.

\subsection{Decomposition}

With $M_L$ and $F_L$ as in Section~\ref{sec:setting}, $\EE\,T^{n_k}=T^{u_k}M_{L_k}$: the expectation is a
Ces\`aro average over the window. We
decompose
\[
  \sum_{k<N}T^{n_k}f=W_N+R_Nf,\qquad W_N:=\sum_{k<N}T^{u_k}M_{L_k}f,\qquad
  R_Nf:=\sum_{k<N}\bigl(T^{n_k}-\EE\,T^{n_k}\bigr)f .
\]
The polynomials $Y_k(\theta)=e(n_k\theta)-\EE\,e(n_k\theta)$ satisfy~\eqref{eq:Yk} with $D_k=u_{k+1}$,
since their frequencies lie in $[u_k,u_k+l_k]\subset[0,u_{k+1}]$; moreover $u_{n+1}\leq(n+3)^A$, so that
$\vartheta_n=O(\log n)$. By Theorem~\ref{th:fluct}, for every $\omega\in\Omega_0$, every
contraction $T$ and every $f\in L^2(\mu)$,
\begin{equation}\label{eq:fluctII}
  \frac{R_Nf}N=o\bigl(N^{-1/2}\log N\,\Lambda_\eta(N)\bigr)\quad\mu\text{-a.s.}
\end{equation}

\subsection{The expectation: a positive envelope}

We use the envelope $\kappa_\beta$ and Lemma~\ref{lem:dirichlet} of Section~\ref{sec:setting}.

\begin{proposition}\label{prop:WII}
Let $f$ satisfy~\eqref{eq:Hbeta} with $Pf=0$, and set
\[
  b_k:=\sqrt{\kappa_\beta(L_k)},\qquad H_N:=\sum_{k<N}b_k .
\]
Then, for every $\eta>0$, $\mu$-almost surely,
\[
  \frac{W_N}N=o\Bigl(\frac{H_N}N\,\Lambda_\eta(N)\Bigr).
\]
This bound depends only on the window sizes, not on the sequence $(u_k)$.
\end{proposition}

\begin{proof}
Let $g_k:=T^{u_k}M_{L_k}f$. Since $T^{u_k}$ is a contraction, Lemma~\ref{lem:dirichlet} gives
$\|g_k\|_2\leq C_\beta^{1/2}b_k$. Let $Z_N:=\sum_{k<N}|g_k|$, a non-decreasing sequence of non-negative
functions with $|W_N|\leq Z_N$ and $\|Z_N\|_2\leq C_\beta^{1/2}H_N$ by Minkowski's inequality. Note that
$0<b_k\leq1$, since $\kappa_\beta(L)\leq\kappa_\beta(1)=1$ for $L\geq1$.

If $H_\infty:=\sum_kb_k<\infty$, then $Z_\infty:=\lim_NZ_N$ satisfies $\|Z_\infty\|_2\leq C_\beta^{1/2}H_\infty$ by
Beppo Levi's theorem, so $W_N=O(1)$ $\mu$-a.e., which gives the claim since $H_N\geq b_0>0$ and
$\Lambda_\eta(N)\to\infty$. Otherwise $H_N\to\infty$, and for $j\geq0$ we let $\tau_j:=\min\{N:H_N\geq2^j\}$.
Since $b_k\leq1$, one has $2^j\leq H_{\tau_j}<2^j+1\leq2^{j+1}$. By Beppo Levi's theorem,
\[
  \int\sum_j\frac{Z_{\tau_j}^2}{4^{j+1}\,w_j}\,d\mu\leq C_\beta\sum_j\frac1{w_j}<\infty,\qquad
  w_j=(j+2)\bigl(\log(j+2)\bigr)^{1+\eta},
\]
so $Z_{\tau_j}=o\bigl(2^j\sqrt{w_j}\bigr)$ $\mu$-a.e. For $\tau_j\leq N<\tau_{j+1}$, one has
$2^j\leq H_{\tau_j}\leq H_N\leq N$, hence $2^{j+1}\leq2H_N$ and $\sqrt{w_{j+1}}\leq C\Lambda_\eta(N)$, and the
monotonicity of $(Z_N)$ gives
$|W_N|\leq Z_N\leq Z_{\tau_{j+1}}=o\bigl(2^{j+1}\sqrt{w_{j+1}}\bigr)=o\bigl(H_N\Lambda_\eta(N)\bigr)$.
No monotonicity of $(L_k)$ is needed.
\end{proof}

\subsection{Main result for Model II}

\begin{theorem}\label{th:modelII}
There is an event $\Omega_0$ with $\PP(\Omega_0)=1$ such that, for every $\omega\in\Omega_0$, every
contraction $T$ of every space $L^2(\mu)$, every $f$ satisfying~\eqref{eq:Hbeta} and every
$\eta>0$, $\mu$-almost surely,
\[
  \frac1N\sum_{k<N}T^{n_k}f-Pf=o\Biggl(\frac1N\sum_{k<N}\sqrt{\kappa_\beta(L_k)}\,\Lambda_\eta(N)
  +N^{-1/2}\log N\,\Lambda_\eta(N)\Biggr).
\]
In particular, the averages converge to $Pf$ as soon as
\[
  \frac1N\sum_{k<N}\sqrt{\kappa_\beta(L_k)}=O\bigl(\Lambda_\eta(N)^{-1}\bigr)\quad\text{for some }\eta>0,
\]
which holds for instance if $L_k\geq(\log(k+2))^{c}$ with $c>1/\min(\beta,2)$.
\end{theorem}

\begin{proof}
Combine~\eqref{eq:fluctII} and Proposition~\ref{prop:WII}. For the last claim, let
$\beta'=\min(\beta,2)$. Then $\sqrt{\kappa_\beta(L)}\leq CL^{-\beta'/2}\sqrt{1+\log L}$, a non-increasing function of $L$
for $L$ large, so $L_k\geq(\log(k+2))^c$ gives
$\sqrt{\kappa_\beta(L_k)}\leq C(\log(k+2))^{-c\beta'/2}\sqrt{\log\log(k+3)}$. If $c>1/\beta'$, then
$c\beta'/2>1/2$, so this is $o\bigl(\Lambda_\eta(k)^{-1}\bigr)$ for every $\eta>0$, and so are its Ces\`aro
means, $\Lambda_\eta$ being slowly varying.
\end{proof}

\begin{remark}[Growth of the windows is needed]\label{rem:growth}
Theorem~\ref{th:modelII} is a bound; its right-hand side need not tend to $0$ for all admissible windows.
For instance, if $u_k=2k$, $L_k=1$ (no randomness) and $T=-I$, then $\frac1N\sum_{k<N}T^{u_k}f=f$ for every
$N$, whereas $Pf=0$ and $f$ satisfies~\eqref{eq:Hbeta} for every $\beta$. Some growth of $(L_k)$, or some
arithmetic information on $(u_k)$, is therefore necessary.
\end{remark}

\begin{corollary}[Windows reaching the rate $N^{-1/2}$]\label{cor:windows}
Assume that
\[
  \sum_{k<N}\sqrt{\kappa_\beta(L_k)}=O\bigl(\sqrt N\log(N+2)\bigr).
\]
Then, universally,
\[
  \frac1N\sum_{k<N}T^{n_k}f-Pf=o\bigl(N^{-1/2}\log N\,\Lambda_\eta(N)\bigr).
\]
This holds with $L_k\asymp(k+1)^{1/\min(\beta,2)}$ for every $\beta>0$: then $\sum_{k<N}\sqrt{\kappa_\beta(L_k)}$
is $O(\sqrt N)$ if $\beta\neq2$ and $O(\sqrt{N\log N})$ if $\beta=2$.
\end{corollary}

\begin{proof}
For $\beta<2$, $\sqrt{\kappa_\beta(L_k)}\asymp(k+1)^{-1/2}$; for $\beta>2$, $\sqrt{\kappa_\beta(L_k)}=L_k^{-1}\asymp(k+1)^{-1/2}$;
for $\beta=2$, $\sqrt{\kappa_2(L_k)}\asymp\sqrt{\log(k+2)/(k+1)}$. Summing gives the stated orders.

Apply the decomposition to $g=f-Pf$. By Proposition~\ref{prop:WII}, the contribution of the expectation
is $o(N^{-1/2}\log N\,\Lambda_\eta(N))$ under the assumed bound on $H_N$. Combining this with~\eqref{eq:fluctII}
proves the claim. For the particular windows above, $H_N=O(\sqrt{N\log N})$, so the contribution of the
expectation is even $o\bigl(N^{-1/2}(\log N)^{1/2}\Lambda_\eta(N)\bigr)$.
\end{proof}

These windows are sufficient, not necessary: they give a sufficient polynomial threshold for the
estimates of Theorem~\ref{th:modelII}, which ignore the arithmetic of $(u_k)$, and these estimates
allow logarithmic reductions of the window sizes.

\begin{example}[$u_k=\lfloor k^a\rfloor$]\label{ex:ka}
For $a>1$, $u_{k+1}-u_k\geq ak^{a-1}-1$. Write $\beta'=\min(\beta,2)$. The windows
$L_k\asymp(k+1)^{1/\beta'}$ of Corollary~\ref{cor:windows} fit in the gaps, with a sufficiently small
constant and for $k$ large (finitely many terms are irrelevant), if and only if $1/\beta'\leq a-1$:

\begin{center}
\renewcommand{\arraystretch}{1.3}
\begin{tabular}{llll}
\toprule
$a$ & condition on $\beta$ & $0<\beta<2$ & $\beta\geq2$ \\
\midrule
$3/2$ & $\beta\geq2$ & --- & $L_k\asymp(k+1)^{1/2}$ \\
$2$ & $\beta\geq1$ & $L_k\asymp(k+1)^{1/\beta}$ & $L_k\asymp(k+1)^{1/2}$ \\
$3$ & $\beta\geq1/2$ & $L_k\asymp(k+1)^{1/\beta}$ & $L_k\asymp(k+1)^{1/2}$ \\
\bottomrule
\end{tabular}
\end{center}

\noindent If $\beta'<1/(a-1)$, windows of the order of the gap, $L_k\asymp(k+1)^{a-1}$, give the bound
$o\bigl(N^{-(a-1)\beta'/2}(\log N)^{c}\bigr)$ for the expectation, for some $c$ depending on $\beta$. The
condition $1/\beta'\leq a-1$ concerns this construction only: it is not a necessary condition for the
convergence of the perturbed averages along $\lfloor k^a\rfloor$, since Theorem~\ref{th:modelII} ignores the
arithmetic of the base points.
\end{example}

\begin{proposition}[Lower bound: selection noise]\label{prop:barrierII}
Assume $L_k$ is even for all $k$ (so that $u_{k+1}-u_k\geq2$). Let $T=-I$ and $f\neq0$. Then $f$ satisfies~\eqref{eq:Hbeta} for every
$\beta$, and for almost every $\omega$,
\[
  \limsup_{N\to\infty}\sqrt{\frac N{2\log\log N}}\,\Bigl|\frac1N\sum_{k<N}T^{n_k}f\Bigr|=|f|.
\]
\end{proposition}

\begin{proof}
For $L$ even, $F_L(1/2)=0$, so $\EE(-1)^{n_k}=0$ and $W_N=0$. The variables $(-1)^{n_k}$ are independent,
centred, with variance $1$; apply Kolmogorov's law of the iterated logarithm~\cite{Kolmogorov29}.
\end{proof}

Thus, as in Model I, the power $N^{-1/2}$ reached in Corollary~\ref{cor:windows} is produced by the
selection noise and is optimal up to logarithmic factors.

\subsection{Optimality of the window exponent}

Let $L_k\asymp(k+1)^\delta$ with $\delta>0$, and $\beta':=\min(\beta,2)$. Then $\sqrt{\kappa_\beta(L_k)}\asymp(k+1)^{-\delta \beta'/2}$,
times $\sqrt{\log(k+2)}$ if $\beta=2$, and Theorem~\ref{th:modelII} gives, for all admissible base points, the rate
$N^{-r_{\mathrm{II}}}$ up to logarithmic factors, with $r_{\mathrm{II}}:=\min(\delta \beta'/2,1/2)$. For $\delta \beta'\geq1$, the
power $N^{-1/2}$ cannot be improved by Proposition~\ref{prop:barrierII} (with windows of even length). For
$\delta \beta'<1$, the following construction shows that the exponent $\delta \beta'/2$ cannot be improved either when the
base points are arbitrary.

\begin{proposition}[Optimality of the window exponent]\label{prop:rII}
Let $\beta>0$, $\beta':=\min(\beta,2)$ and $\delta>0$ with $\delta \beta'<1$. There are base points $(u_k)$ with
$u_k\leq(k+2)^{1+\delta}$ and windows with $L_k\asymp(k+1)^\delta$ such that, for the rotation $(T,f)$ of
Lemma~\ref{lem:kronecker}, for almost every $\omega$, $A_Nf/\sqrt{\kappa_\beta(N^\delta)}$ does not converge to $0$
in measure; in particular, $A_Nf$ is not $o\bigl(\sqrt{\kappa_\beta(N^\delta)}\bigr)$ $\mu$-almost everywhere.
\end{proposition}

\begin{proof}
Let $Q_j:=4^j$ and $N_j:=\lceil Q_j^{1/\delta}\rceil$. Since $N_{j+1}/N_j\to4^{1/\delta}>1$, there are $c_\delta>0$ and $j_0\geq1$ such
that $N_{j+1}-N_j\geq c_\delta N_{j+1}$ and $N_{j+1}^\delta\leq8Q_j$ for $j\geq j_0$; let
$I_j:=[N_j,N_{j+1})$. For $k<N_{j_0}$ let $u_k:=k$ and $L_k:=1$; for $k\in I_j$, $j\geq j_0$, let $u_k:=kQ_j$ and
$L_k:=(Q_j-1)/3$, an integer since $Q_j\equiv1\pmod3$. For $k\in I_j$, $Q_j\leq k^\delta\leq N_{j+1}^\delta\leq8Q_j$, so $L_k\asymp(k+1)^\delta$ and $u_k\leq k^{1+\delta}$. The windows are disjoint: $u_{k+1}-u_k\geq Q_j>l_k$ for
$k,k+1\in I_j$, and the jumps between consecutive blocks are larger.

\emph{The expectation on a block.} Let $\mathcal E_j:=|I_j|^{-1}\sum_{k\in I_j}T^{u_k}M_{L_k}f$. For $k\in I_j$ and $i\leq j$, $Q_i$
divides $u_k$, and $3L_k=Q_j-1\equiv Q_i-1\pmod{Q_i}$, so $L_k\equiv(Q_i-1)/3\pmod{Q_i}$, $3$ being invertible
modulo $Q_i$. Since $(Q_i-1)/(3Q_i)\in[\frac14,\frac13)$,
\[
  |F_{L_k}(1/Q_i)|=\frac{|\sin(\pi L_k/Q_i)|}{L_k\sin(\pi/Q_i)}\geq\frac{\sin(\pi/4)\,Q_i}{\pi L_k}\geq\frac{Q_i}{2Q_j}.
\]
By Lemma~\ref{lem:kronecker}, since $e(u_k/Q_i)=1$ and $L_k$ does not depend on $k\in I_j$,
\[
  \|\mathcal E_j\|_2^2\geq\sum_{i\leq j}Q_i^{-\beta}\frac{Q_i^2}{4Q_j^2}=\frac1{4Q_j^2}\sum_{i\leq j}Q_i^{2-\beta}\geq c_\beta\,\kappa_\beta(Q_j),
\]
and $\mu(|\mathcal E_j|\geq\|\mathcal E_j\|_2/\sqrt2)\geq\frac18$.

\emph{Conclusion.} Let $s_j:=\sqrt{\kappa_\beta(Q_j)}$, and let $\omega$ be in the event of~\eqref{eq:fluctII}. Since
$|I_j|\geq c_\delta N_{j+1}$, the fluctuation on the block satisfies
$|I_j|^{-1}(R_{N_{j+1}}f-R_{N_j}f)=o\bigl(N_j^{-1/2}(\log N_j)^3\bigr)$, which is $o(s_j)$ since
$s_j\geq Q_j^{-\beta'/2}\geq cN_j^{-\delta \beta'/2}$ and $\delta \beta'<1$. If $A_Nf/\sqrt{\kappa_\beta(N^\delta)}\to0$ in
measure, then, since $\kappa_\beta$ is non-increasing and $N_j^\delta\geq Q_j$,
$(N_{j+1}s_j)^{-1}\sum_{k\in I_j}T^{n_k}f=(N_{j+1}s_j)^{-1}(N_{j+1}A_{N_{j+1}}f-N_jA_{N_j}f)\to0$ in measure, hence,
since $|I_j|\geq c_\delta N_{j+1}$,
$\mathcal E_j/s_j=(|I_j|s_j)^{-1}\sum_{k\in I_j}T^{n_k}f-(|I_j|s_j)^{-1}(R_{N_{j+1}}f-R_{N_j}f)\to0$ in measure, which
contradicts the previous step.
\end{proof}

The base points of Proposition~\ref{prop:rII} are chosen to align the phases on each block. The proposition
does not determine the threshold for a given sequence of base points, such as $u_k=\lfloor k^a\rfloor$
(Example~\ref{ex:ka}).

\begin{remark}[Slower windows]\label{rem:slow}
If $(L_k)$ is bounded, $M_{L_k}f$ need not tend to $0$, and $W_N/N$ is then essentially an ergodic average along
$(u_k)$. For $Pf=0$ and $L_k\to\infty$, one has $\|M_{L_k}f\|_2\to0$, possibly too slowly for the
bound of Proposition~\ref{prop:WII} to imply convergence. One approach is to estimate the exponential sums
$\sum_{k<N}e(\theta u_k)$ away from $\theta=0$, for instance by van der Corput's method when $u_k=\lfloor k^a\rfloor$. Krause and Sun~\cite{KrauseSun}
prove pointwise convergence along $\lfloor n^c\rfloor$, $1<c<7/6$, including the $L^1$ endpoint, with
quantitative jump-counting, variation and oscillation estimates, building on Urban--Zienkiewicz and Mirek.
The difference with the present work is that we seek explicit rates of convergence to the limit under a
spectral hypothesis. Combining such exponential sum estimates with the present approach is left for
future work.
\end{remark}

\section{Model III: Lacunary Sequences}\label{sec:modelIII}

In Models~I and~II, under the assumptions of Sections~\ref{sec:modelI} and~\ref{sec:modelII}, the
estimate for the expectation only uses the total mass of a spectral majorant $\nu$ of $f-Pf$ and its
behaviour near $\theta=0$. The relevant kernels are the Ces\`aro kernel in Model~I and the window kernel $F_L$ in Model~II.
When $L_k=1$ for every $k$, $W_N/N$ is the ergodic average along the deterministic sequence $(u_k)$, and the behaviour of
$\sigma_f$ away from $\theta=0$ enters (Remark~\ref{rem:slow}). In this section we consider the extreme case of
a deterministic lacunary sequence, without randomisation. We show that a \emph{global} decay condition
on the Fourier coefficients of $\sigma_f$ provides a sufficient criterion, which is sharp for the block
bound, and that neither the local H\"older condition~\eqref{eq:Hbeta} nor the Rajchman property suffices
in general, even together.

Lacunary sequences such as $a^k$ are badly behaved in general: they have the strong sweeping out
property~\cite{ABJLRW96}, so that no pointwise ergodic theorem holds along them for all bounded
functions; see also~\cite{RosenblattWierdl95}. For lacunary trigonometric series
$\sum\cos(2\pi v_kx)$ on the circle, the central limit theorem of Salem and
Zygmund~\cite{SalemZygmund47}, the law of the iterated logarithm of Erd\H{o}s and
G\'al~\cite{ErdosGal55} and the almost sure invariance principle of Philipp and
Stout~\cite{PhilippStout75} are classical; see~\cite{Zygmund} and~\cite[Section~7.6]{Weber09}. Here the
functions are $T^{v_k}f$ for an arbitrary contraction, and the cancellations are controlled
through $\sigma_f$.

\subsection{Setting}

The Fourier coefficients of $\sigma_f$ are $\hat\sigma_f(h):=\int_\T e(h\theta)\,d\sigma_f(\theta)$,
$h\in\Z$, so that $\hat\sigma_f(-h)=\overline{\hat\sigma_f(h)}$, $\hat\sigma_f(0)=\|f\|_2^2$, and, by the
dilation inequality of Section~\ref{sec:setting}, for all integers $n_k\geq0$ and finitely supported complex coefficients $(c_k)$,
\begin{equation}\label{eq:specIII}
  \Bigl\|\sum_kc_kT^{n_k}f\Bigr\|_2^2\leq\int_\T\Bigl|\sum_kc_k\,e(n_k\theta)\Bigr|^2d\sigma_f(\theta)
  =\sum_{j,k}c_k\overline{c_j}\,\hat\sigma_f(n_k-n_j).
\end{equation}
A sequence $(v_k)_{k\geq0}$ of positive integers is \emph{Hadamard lacunary} with ratio $q>1$ if
$v_{k+1}\geq q\,v_k$ for all $k$. We set $S_N^vf:=\sum_{k<N}T^{v_k}f$ and $A_N^vf:=S_N^vf/N$;
$\Lambda_\eta$ is defined in~\eqref{eq:Lambda}.

\subsection{An almost sure lemma of G\'al--Koksma type}

\begin{lemma}\label{lem:GK}
Let $(\zeta_k)_{k\geq0}$ be a sequence in $L^2(\mu)$ and $K>0$ such that
\begin{equation}\label{eq:linblock}
  \Bigl\|\sum_{k=m}^{n-1}\zeta_k\Bigr\|_2^2\leq K(n-m),\qquad 0\leq m<n .
\end{equation}
Then $Z_N:=\sum_{k<N}\zeta_k=o\bigl(\sqrt N\log N\,\Lambda_\eta(N)\bigr)$ $\mu$-almost surely for every $\eta>0$, and
more generally $Z_N=o\bigl(\sqrt{N\,w_{j_N}}\,\log N\bigr)$ for every positive sequence $(w_j)$ with
$\sum_j1/w_j<\infty$.
\end{lemma}

\begin{proof}
Lemma~\ref{lem:dyadic}(a) with $G(L)=KL$ gives $\|\max_{n\leq2^j}|Z_n|\|_2\leq\sqrt K(j+1)2^{j/2}$, and
Lemma~\ref{lem:dyadic}(b) gives $Z_N=o\bigl((j_N+1)2^{j_N/2}\sqrt{w_{j_N}}\bigr)$, with $2^{j_N}<2N$ and $j_N+1\leq3\log_2N$
for $N\geq2$.
\end{proof}

With $w_j=(j+1)^{1+\varepsilon}$, Lemma~\ref{lem:GK} is Theorem~3 of G\'al and
Koksma~\cite{GalKoksma50} with exponent~$2$ and a linear bound; see~\cite[Section~8.4]{Weber09}. The
proof only uses~\eqref{eq:linblock} for the dyadic intervals $[i2^r,(i+1)2^r)$, whatever their position: a bound
uniform in the position of the block, not stationarity, is the property needed below.

\subsection{Fourier decay and the lacunary block bound}

For the full sequence, contractivity gives
$\|\sum_{m\leq k<n}T^kf\|_2\leq\|\sum_{k<n-m}T^kf\|_2$. For a lacunary sequence, the frequencies
$v_k$, $m\leq k<n$, depend on $m$: for $v_k=a^k$, $\sum_{m\leq k<n}e(a^k\theta)=\sum_{i<n-m}e(a^i\varphi)$ with
$\varphi=a^m\theta\bmod1$. A global decay of $\hat\sigma_f$ gives a bound uniform in $m$.

\begin{proposition}[Lacunary block bound]\label{prop:blockIII}
Let $(v_k)$ be Hadamard lacunary with ratio $q>1$, and assume
\begin{equation*}\label{eq:D}
  A_f:=\sup_{h\in\Z}\,\log(e+|h|)\,|\hat\sigma_f(h)|<\infty .
  \tag{D}
\end{equation*}
Let $c_q>0$ be such that $\log(e+(1-q^{-1})q^k)\geq c_q\,k$ for all $k\geq1$. Then, with
$K:=\|f\|_2^2+2A_f/c_q$, $\|\sum_{k=m}^{n-1}T^{v_k}f\|_2^2\leq K(n-m)$ for all $0\leq m<n$.
\end{proposition}

\begin{proof}
By~\eqref{eq:specIII}, $\|\sum_{k=m}^{n-1}T^{v_k}f\|_2^2\leq(n-m)\|f\|_2^2+2\sum_{m\leq j<k<n}|\hat\sigma_f(v_k-v_j)|$.
For $j<k$, $v_k-v_j\geq v_k-v_{k-1}\geq(1-q^{-1})v_k\geq(1-q^{-1})q^k$, so
$|\hat\sigma_f(v_k-v_j)|\leq A_f/(c_q\,k)$ by~\eqref{eq:D}. There are $k-m$ indices $j$ with $m\leq j<k$,
hence
\[
  \sum_{m\leq j<k<n}|\hat\sigma_f(v_k-v_j)|\leq\frac{A_f}{c_q}\sum_{k=m+1}^{n-1}\frac{k-m}k\leq\frac{A_f}{c_q}\,(n-m).
\]
The cross sum is thus bounded by a multiple of the length of the block, which is all that
Lemma~\ref{lem:GK} requires.
\end{proof}

\begin{theorem}[Model III]\label{th:modelIII}
Let $T$ be a contraction of $L^2(\mu)$, and let $f\in L^2(\mu)$ satisfy~\eqref{eq:D} for its spectral
measure $\sigma_f$ with respect to $T$. Then, for every Hadamard lacunary sequence $(v_k)$ and every
$\eta>0$, $\mu$-almost surely,
\[
  A_N^vf=o\Bigl(\frac{(\log N)^{3/2}(\log\log N)^{(1+\eta)/2}}{\sqrt N}\Bigr)=o\bigl(N^{-1/2}\log N\,\Lambda_\eta(N)\bigr).
\]
\end{theorem}

\begin{proof}
Apply Lemma~\ref{lem:GK} to $\zeta_k:=T^{v_k}f$; condition~\eqref{eq:linblock} is
Proposition~\ref{prop:blockIII}.
\end{proof}

Condition~\eqref{eq:D} gives $\hat\sigma_f(h)\to0$, so $\sigma_f$ has no atoms (Remark~\ref{rem:atoms}). Since
$\sigma_f(\{0\})=\lim_N\langle\frac1N\sum_{n<N}T^nf,f\rangle=\|Pf\|_2^2$ by the mean ergodic theorem, $Pf=0$: the sums
$S_N^vf$ are centred, and the rate of Theorem~\ref{th:modelIII} is a rate of convergence to $Pf$.

\begin{corollary}\label{cor:decay}
Condition~\eqref{eq:D} holds if $|\hat\sigma_f(h)|\leq C(1+|h|)^{-\rho}$ for some $\rho>0$, or if
$|\hat\sigma_f(h)|\leq C(\log(e+|h|))^{-\rho}$ for some $\rho\geq1$. Moreover, with
$\psi_f(t):=\sup_{|h|\geq t}|\hat\sigma_f(h)|$, condition~\eqref{eq:D} is equivalent, for any fixed $c>0$ and
$q>1$, to $\sup_{k\geq1}k\,\psi_f(c\,q^k)<\infty$.
\end{corollary}

\begin{proof}
The first two claims are immediate. If~\eqref{eq:D} holds, $k\,\psi_f(cq^k)\leq k\,A_f/\log(e+cq^k)$ is
bounded. Conversely, if $k\,\psi_f(cq^k)\leq M$ for $k\geq1$, then for $|h|\geq cq$ the integer
$k:=\lfloor\log(|h|/c)/\log q\rfloor\geq1$ satisfies $cq^k\leq|h|$, so
$|\hat\sigma_f(h)|\leq\psi_f(cq^k)\leq M/k\leq C/\log(e+|h|)$; for $|h|<cq$, $|\hat\sigma_f(h)|\leq\|f\|_2^2$.
\end{proof}

By Theorem~\ref{th:tandori} (Section~\ref{sec:tandori}), the estimate of Theorem~\ref{th:modelIII} fails
at $\eta=0$ in the class of all contractions.

The exponent $1$ of the logarithm in~\eqref{eq:D} cannot be lowered as far as the linear block bound
is concerned, and the Rajchman property alone does not give a linear block bound.

\begin{example}[Rajchman measures without linear block bound]\label{ex:sharp}
Fix $0<\alpha<1$, let $\lambda_r$ be the uniform probability on $[-6^{-(r+2)},6^{-(r+2)}]$, and
$\nu:=C_\alpha\sum_{r\geq1}r^{-1-\alpha}\lambda_r$, with $C_\alpha$ normalising the mass. The measure $\nu$
is absolutely continuous, hence Rajchman. Moreover $|\hat\lambda_r(h)|\leq\min(1,6^{r+2}/(2\pi|h|))$, so
that, for $|h|\geq6$ and $R:=\lfloor\log_6|h|\rfloor\geq1$,
\[
  |\hat\nu(h)|\leq C_\alpha\sum_{r\leq R}r^{-1-\alpha}\frac{6^{r+2}}{2\pi|h|}+C_\alpha\sum_{r>R}r^{-1-\alpha}
  \lesssim\frac{6^R}{|h|}\,R^{-1-\alpha}+R^{-\alpha}\lesssim R^{-1-\alpha}+R^{-\alpha},
\]
since the first sum is dominated by its last term and $6^R\leq|h|$; hence
$|\hat\nu(h)|\leq C(\log(e+|h|))^{-\alpha}$ for all $h$. Let $T$ be the
multiplication by $e(\theta)$ on $L^2(\nu)$ and $f=1$, so that $\sigma_f=\nu$. For $|\theta|\leq6^{-(N+2)}$ and
$k<N$, $|6^k\theta|\leq6^{-3}$, hence $|\sum_{k<N}e(6^k\theta)|\geq N/2$; since $\lambda_r$ is carried by
$[-6^{-(N+2)},6^{-(N+2)}]$ for $r\geq N$,
\[
  \Bigl\|\sum_{k<N}T^{6^k}f\Bigr\|_2^2\geq\frac{N^2}4\,C_\alpha\sum_{r\geq N}r^{-1-\alpha}\geq c_\alpha N^{2-\alpha}.
\]
No bound $K(n-m)$ can hold, even for the blocks starting at $0$. This concerns the block bound only;
the almost sure behaviour under the Rajchman property alone is described in Example~\ref{ex:rajchman}.
\end{example}

\begin{remark}[Slower logarithmic decay]\label{rem:slowdecay}
If $|\hat\sigma_f(h)|\leq A(\log(e+|h|))^{-\alpha}$ for all $h$, with $0<\alpha<1$, the proof of
Proposition~\ref{prop:blockIII}, with $(k-m)k^{-\alpha}\leq(k-m)^{1-\alpha}$, gives
\[
  \Bigl\|\sum_{k=m}^{n-1}T^{v_k}f\Bigr\|_2^2\leq(n-m)\|f\|_2^2+\frac{2A}{c_q^{\alpha}}\sum_{r=1}^{n-m-1}r^{1-\alpha}
  \leq K(n-m)^{2-\alpha},\qquad0\leq m<n,
\]
with $K:=\|f\|_2^2+2A/c_q^\alpha$. Lemma~\ref{lem:dyadic}, with $G(L)=KL^{2-\alpha}$ and
$2-\alpha>1$, gives $\|\max_{n\leq2^j}|S_n^vf|\|_2\leq C2^{j(2-\alpha)/2}$, hence
$A_N^vf=o\bigl(N^{-\alpha/2}\Lambda_\eta(N)\bigr)$ $\mu$-almost surely. By Example~\ref{ex:sharp}, the order
$(n-m)^{2-\alpha}$ of this block bound cannot be improved in general; this is not a pointwise lower bound.
\end{remark}

\begin{example}[Mixing systems]\label{ex:mixing}
If $T$ is the Koopman operator of a measure-preserving transformation which is polynomially mixing for
a class $W\subset L^2(\mu)$ of centred observables, $|\langle T^ng,h\rangle|\leq C\|g\|_W\|h\|_W(1+n)^{-\rho}$,
then $|\hat\sigma_f(n)|\leq C\|f\|_W^2(1+|n|)^{-\rho}$ for $f\in W$, and Theorem~\ref{th:modelIII} applies along
every Hadamard lacunary sequence; by Corollary~\ref{cor:decay}, a logarithmic rate of mixing
$(\log n)^{-\rho}$, $\rho\geq1$, suffices. Condition~\eqref{eq:D} also holds when $\sigma_f$ has a H\"older
continuous density. The power $1/2$ in the bound for the sums cannot be reduced. For the Bernoulli shift on
$\{-1,1\}^{\Z}$ and $f(x)=x_0$, the functions $T^{v_k}f=x_{v_k}$ are i.i.d., $\sigma_f$ is the Lebesgue
measure, $\hat\sigma_f(h)=0$ for $h\neq0$, \eqref{eq:D} holds, and $\limsup_N|S_N^vf|/\sqrt{2N\log\log N}=1$ almost surely by
Kolmogorov's law of the iterated logarithm~\cite{Kolmogorov29}.
\end{example}

\subsection{Neither the H\"older condition nor the Rajchman property suffices}

For the full sequence the Dirichlet kernel has no significant cancellation only near $0$, since
$|\sum_{k<N}e(k\theta)-N|\leq\pi N^2|\theta|$. For $v_k=a^k$, with $a\geq2$ an integer, non-cancellation also
occurs far from $0$: for $\theta=1/a+a^{-r}$, $r=\lfloor\sqrt N\rfloor$, one has $a^k\theta=a^{k-1}+a^{k-r}\in\Z$
for $k\geq r$, hence $e(a^k\theta)=1$ for $k\geq r$ and $|\sum_{k<N}e(a^k\theta)|\geq N-2r$, while $\theta$ is close
to $1/a$. The following example shows that~\eqref{eq:Hbeta} alone does not
imply convergence to zero along lacunary sequences.

\begin{example}[A Cantor-measure counterexample]\label{ex:cantor}
Let $\varepsilon_1,\varepsilon_2,\ldots$ be i.i.d.\ Bernoulli$(1/2)$ variables with values in $\{0,1\}$,
$\theta:=\sum_{r\geq1}\varepsilon_r6^{-r}\in[0,1/5]$, and $\nu$ the distribution of $\theta$, carried by
$\mathcal C:=\{\sum_{r\geq1}\varepsilon_r6^{-r}:\varepsilon_r\in\{0,1\}\}$.

\emph{Non-atomic and H\"older at $\theta=0$.} The probability that $\theta$ has prescribed first $r$
base-six digits is $2^{-r}$, so $\nu$ has no atoms. For $t\in[6^{-(r+1)},6^{-r})$, $\theta\leq t$ forces the
first $r$ digits to vanish, so $\nu([0,t])\leq2^{-r}\leq2t^{\log2/\log6}$; since $\nu$ is carried by
$[0,1/5]$, it satisfies~\eqref{eq:Hbeta} with $\beta=\log2/\log6$.

\emph{A system.} Let $X=\T\times\T$, $\mu=\nu\otimes\lambda$ with $\lambda$ the Lebesgue measure,
 $\tau(\theta,x)=(\theta,x+\theta)$, $T$
the Koopman operator of $\tau$, and $f(\theta,x)=e(x)$. Then $\int f\,d\mu=0$,
$T^nf(\theta,x)=e(x+n\theta)$ and $\langle T^nf,f\rangle=\int e(n\theta)\,d\nu$, so $\sigma_f=\nu$.
Since $T$ is unitary, $\|Pf\|_2^2=\sigma_f(\{0\})=\nu(\{0\})=0$, so $Pf=0$ (the system is not ergodic, and
$\int f\,d\mu=0$ alone would not suffice).

\emph{No convergence to zero.} Multiplication by $6$ modulo $1$ maps $\mathcal C$ into itself, so
$6^k\theta\bmod1\in[0,1/5]$ and $\mathrm{Re}\,e(6^k\theta)\geq\cos(2\pi/5)=:c>0$ for all $k\geq0$ and
$\theta\in\mathcal C$. With $v_k=6^k$, $A_N^vf(\theta,x)=e(x)N^{-1}\sum_{k<N}e(6^k\theta)$, hence
$|A_N^vf|\geq c$ for all $N$, $\mu$-almost everywhere. More precisely, multiplication by $6$ modulo $1$ acts
on the digits $(\varepsilon_r)$ as the shift, which preserves their product law and is ergodic; by Birkhoff's
theorem, $N^{-1}\sum_{k<N}e(6^k\theta)\to\int_\T e(t)\,d\nu(t)=\hat\nu(1)$ for $\nu$-almost every $\theta$, hence
$A_N^vf\to\hat\nu(1)\,e(x)\neq0=Pf$ $\mu$-almost everywhere: the averages converge, but not to $Pf$.

The measure $\nu$ is not Rajchman: $\hat\nu(6^k)=\hat\nu(1)$ for all $k$, since multiplying by $6^k$
shifts the i.i.d.\ digits, and $\mathrm{Re}\,\hat\nu(1)\geq c$; thus $\hat\nu(h)$ does not tend to $0$,
and~\eqref{eq:D} fails.
\end{example}

\begin{example}[The Rajchman property does not suffice]\label{ex:rajchman}
Let $(v_k)$ be Hadamard lacunary. Lacunary sequences have the strong sweeping out
property~\cite{ABJLRW96}: in every aperiodic measure-preserving system $(X,\mu,\tau)$ and for every
$\varepsilon>0$, there is a set $E$ with $\mu(E)<\varepsilon$ such that
$\limsup_NN^{-1}\sum_{k<N}\mathbf 1_E\circ\tau^{v_k}=1$ and $\liminf_NN^{-1}\sum_{k<N}\mathbf 1_E\circ\tau^{v_k}=0$
almost everywhere; see~\cite{MRW23} for this formulation. Let $\tau$ be the two-sided Bernoulli shift on
$\{-1,1\}^{\Z}$ with the product of the uniform measures, $T$ its Koopman operator, $E$ such a set with
$\varepsilon<1$, and $g:=\mathbf 1_E-\mu(E)$. Then $\mu(E)>0$, $g$ is bounded and $Pg=0$, and, since $\tau$ is
mixing, $\hat\sigma_g(h)=\langle T^hg,g\rangle\to0$ as $h\to+\infty$, hence also as $h\to-\infty$: $\sigma_g$ is a
Rajchman measure. (It is even absolutely continuous, since the Bernoulli shift has Lebesgue spectrum on
the orthogonal complement of the constants.) Nevertheless,
\[
  \limsup_NA_N^vg=1-\mu(E)>0,\qquad\liminf_NA_N^vg=-\mu(E)<0\qquad\mu\text{-almost everywhere},
\]
so $A_N^vg$ diverges almost everywhere. On the other hand, $A_N^vg\to0$ in $L^2(\mu)$. Indeed, let
$H\geq1$; for each $j$ there are at most $2H+1$ indices $k$ with $|v_k-v_j|\leq H$, so that,
by~\eqref{eq:specIII},
\[
  \|S_N^vg\|_2^2\leq\sum_{j,k<N}|\hat\sigma_g(v_k-v_j)|\leq(2H+1)N\|g\|_2^2+N^2\sup_{|h|>H}|\hat\sigma_g(h)|,
\]
and $\limsup_N\|A_N^vg\|_2^2\leq\sup_{|h|>H}|\hat\sigma_g(h)|$, which tends to $0$ as $H\to\infty$.
Thus the Rajchman property ensures convergence in norm, but by itself gives no general guarantee of
almost everywhere convergence. Condition~\eqref{eq:D} supplies sufficient quantitative control in Theorem~\ref{th:modelIII}.
\end{example}

\begin{example}[Rajchman measures vanishing near $\theta=0$]\label{ex:gap}
Let $v_k=2^k$. The previous example can be modified so that the spectral measure also vanishes in a
neighbourhood of $\theta=0$, hence satisfies~\eqref{eq:Hbeta} for every $\beta>0$. Fix $0<a<\frac12$ and let
$K(\theta):=(1-|\theta|/a)_+$ for $\theta\in\T$; its Fourier coefficients are $c_0=a$ and
$c_j=a\bigl(\sin(\pi aj)/(\pi aj)\bigr)^2\geq0$ for $j\neq0$, so that $K(\theta)=\sum_jc_je(j\theta)$,
$\sum_j|c_j|<\infty$ and $\sum_jc_j=K(0)=1$. Let $\tau$ and $T$ be as in Example~\ref{ex:rajchman} and, by the strong
sweeping out property, $E$ a set with $\mu(E)<a$ such that $\limsup_NN^{-1}\sum_{k<N}\mathbf 1_E\circ\tau^{2^k}=1$ almost
everywhere; then $p:=\mu(E)>0$. Let $g:=\mathbf 1_E-p$ and $h:=\sum_jc_jT^jg$, a uniformly convergent series. Since
$c_j\geq0$ and $\sum_jc_j=1$,
\[
  h=\sum_jc_j\,\mathbf 1_E\circ\tau^j-p\geq a\,\mathbf 1_E-p .
\]
On $X\times\{-1,1\}$, with the product of $\mu$ and of the uniform measure, let $S(x,y):=(\tau x,-y)$, $U$ its
Koopman operator and $F(x,y):=y\,h(x)$, a bounded function.

\emph{Spectral properties.} One has $\langle T^mh,h\rangle=\int_\T e(m\theta)K(\theta)^2d\sigma_g(\theta)$, so
$\sigma_h=K^2\sigma_g$ is absolutely continuous and carried by $\{|\theta|\leq a\}$. Since
$U^mF(x,y)=(-1)^my\,h(\tau^mx)$, one has $\langle U^mF,F\rangle=(-1)^m\langle T^mh,h\rangle$, and $\sigma_F$ is the image
of $\sigma_h$ under $\theta\mapsto\theta+\frac12$: it is absolutely continuous, hence Rajchman, and vanishes on
$\{|\theta|<\frac12-a\}$. The transformation $S$ is ergodic: an $S$-invariant function is invariant under
$S^2(x,y)=(\tau^2x,y)$, hence constant on each fibre $X\times\{y\}$, since $\tau^2$ is ergodic, and $S$ exchanges the
two fibres. Hence $PF$ is constant, and $PF=0$ since $F$ has integral zero.

\emph{Divergence.} For $k\geq1$, $U^{2^k}F(x,y)=y\,h(\tau^{2^k}x)$, so that
\[
  |A_N^vF(x,y)|\geq\frac1N\sum_{k<N}h(\tau^{2^k}x)-\frac{2\|h\|_\infty}N
  \geq\frac aN\sum_{k<N}\mathbf 1_E(\tau^{2^k}x)-p-\frac{2\|h\|_\infty}N ,
\]
and $\limsup_N|A_N^vF|\geq a-p>0$ almost everywhere. On the other hand, $A_N^vF\to0$ in $L^2$ by the computation of
Example~\ref{ex:rajchman}, since $\sigma_F$ is Rajchman; along a subsequence, $A_N^vF\to0$ almost everywhere. Hence
$A_N^vF$ diverges almost everywhere. For such an $F$, the Ces\`aro sums are even bounded in $L^2$, since
$|\sum_{k<N}e(k\theta)|\leq1/(2|\theta|)\leq1/(1-2a)$ on the support of $\sigma_F$: the obstruction is specific to the
lacunary times.
\end{example}

\begin{remark}[Atoms]\label{rem:atoms}
Condition~\eqref{eq:D} implies $\hat\sigma_f(h)\to0$, hence $\sigma_f$ has no atoms. Atoms at rational
frequencies for which the associated periodic average does not vanish are genuine obstructions: for
$v_k=a^k$ and $\theta_0=s/r$, the sequence $a^k\bmod r$ is
eventually periodic, so that $\sum_{k<N}e(a^k\theta_0)=N\,m(\theta_0)+O(1)$, where $m(\theta_0)$ is the
average over a period. If $m(\theta_0)\neq0$, $T$ is unitary and $\sigma_f(\{\theta_0\})>0$, then
$\|S_N^vf\|_2^2\geq\sigma_f(\{\theta_0\})|N\,m(\theta_0)+O(1)|^2$ grows like $N^2$, and for an eigenfunction
$g$ with $Tg=e(\theta_0)g$, $A_N^vg\to m(\theta_0)\,g\neq0$.
\end{remark}

\section{Exact Normalisations}\label{sec:log}

This section concerns the centred sums in the regimes where the power $n^{-1/2}$ is reached, $n$ being the number
of terms: Theorem~\ref{th:modelIII} for lacunary sequences, and, for the random ones, Corollary~\ref{cor:windows},
Corollary~\ref{cor:power} with $0<\alpha<1$ and $\beta\geq1-\alpha$, and Example~\ref{ex:cramer} with $\beta\geq1$. In all
these cases the rate is $n^{-1/2}\log n\,\Lambda_\eta(n)$, and the positive non-decreasing normalisations which hold
universally are exactly characterised by the series $\sum_n(\log n)^2/\lambda(n)^2$ (Theorems~\ref{th:tandori}
and~\ref{th:exact}); in particular, these rates are optimal up to a factor $(\log\log n)^{\eta/2}$ and fail for
$\eta=0$. When the expectation dominates, only the power exponents are shown to be optimal
(Propositions~\ref{prop:smallbeta} and~\ref{prop:rII}).

\subsection{Lacunary sequences: an exact criterion}\label{sec:tandori}

The exact criterion for the class of all contractions uses a theorem of
Tandori~\cite{Tandori57} on orthonormal systems. If $\lambda$ is positive, non-decreasing and
$\sum_n(\log n)^2/\lambda(n)^2=\infty$, there is an orthonormal system $(\varphi_k)_{k\geq1}$ in $L^2[0,1]$ such that
$\limsup_n\lambda(n)^{-1}|\sum_{k=1}^n\varphi_k|=\infty$ almost everywhere; see~\cite[pp.~45--46]{MoriczPanorama}, where $\lambda$ is increasing (for a non-decreasing $\lambda$,
apply it to $(2-1/n)\lambda(n)$, which is increasing and lies between $\lambda$ and $2\lambda$).

\begin{theorem}[An exact criterion]\label{th:tandori}
Let $(v_k)$ be Hadamard lacunary and $\lambda$ a positive non-decreasing function on $\mathbb N^*$. The
following are equivalent:
\begin{enumerate}
\item[(i)] for every contraction $T$ of every space $L^2(\mu)$ and every $f\in L^2(\mu)$
  satisfying~\eqref{eq:D}, $S_N^vf=o(\lambda(N))$ $\mu$-almost everywhere;
\item[(ii)] $\sum_{n\geq2}(\log n)^2/\lambda(n)^2<\infty$.
\end{enumerate}
If~(ii) fails, (i) already fails for a unitary operator $T$ and a function $f$ whose spectral measure is
the Lebesgue measure.
\end{theorem}

\begin{proof}
(ii)$\Rightarrow$(i). By Proposition~\ref{prop:blockIII}, the block bound $K(n-m)$ holds, and
Lemma~\ref{lem:dyadic}(a) with $G(L)=KL$ gives $\|\max_{\ell\leq2^{j+1}}|S_\ell^vf|\|_2^2\leq K(j+2)^2\,2^{j+1}$. Since $\lambda$ is
non-decreasing, $\sum_{2^j\leq n<2^{j+1}}(\log n)^2/\lambda(n)^2\geq2^j(j\log2)^2/\lambda(2^{j+1})^2$, so~(ii) gives
$\sum_j2^jj^2/\lambda(2^{j+1})^2<\infty$. Shifting the index and using $2^{j+1}(j+2)^2\leq64\cdot2^{j-1}(j-1)^2$ for $j\geq2$, we
get $\sum_j2^{j+1}(j+2)^2/\lambda(2^j)^2<\infty$. By Beppo Levi's theorem, $\max_{\ell\leq2^{j+1}}|S_\ell^vf|=o(\lambda(2^j))$
almost everywhere, and, for $2^j\leq N<2^{j+1}$, $|S_N^vf|/\lambda(N)\leq\max_{\ell\leq2^{j+1}}|S_\ell^vf|/\lambda(2^j)$.

(i)$\Rightarrow$(ii). Assume that~(ii) fails, and let $(\varphi_k)$ be Tandori's system. Let $\mu$ be the Lebesgue
measure on $[0,1]^2$, and $e_{v_k}(x,y):=\varphi_{k+1}(x)$ for $k\geq0$. The functions $e(ly)$, $l\neq0$, are
orthonormal and orthogonal to every function of $x$ alone, so we may choose $e_m$, $m\in\Z\setminus\{v_k\}$, among
them, so that $(e_m)_{m\in\Z}$ is orthonormal. Let $Te_m:=e_{m+1}$ on the closed span $H$ of $(e_m)$, and $T:=I$ on
$H^\perp$; $T$ is unitary. For $f:=e_0$ (note that $v_0\geq1$), $\langle T^hf,f\rangle=\mathbf 1_{\{h=0\}}$, so $\sigma_f$ is the
Lebesgue measure and~\eqref{eq:D} holds, while $S_N^vf(x,y)=\sum_{k=1}^N\varphi_k(x)$, so that
$\limsup_N|S_N^vf|/\lambda(N)=\infty$ almost everywhere.
\end{proof}

For $\lambda(N)=\sqrt N(\log N)^{3/2}(\log\log N)^{(1+\eta)/2}$, $N\geq16$, $\eta\ge0$, and $\lambda(N)=\lambda(16)$ for smaller $N$, the tail of the series in~(ii) is
\[
  \sum_{n\ge16}\frac1{n\log n(\log\log n)^{1+\eta}},
\]
which converges if and only if $\eta>0$. Thus the estimate of Theorem~\ref{th:modelIII} holds for
every $\eta>0$ and fails at $\eta=0$ in the class of all contractions. The operator constructed in
the proof need not be a Koopman operator. For the Bernoulli shift and observable of Example~\ref{ex:mixing}, the
order is $\sqrt{N\log\log N}$, and whether the factor can be reduced for Koopman operators of mixing
systems is left open. The necessity part does not use lacunarity: Tandori's system can be placed along any
injective sequence of positive integers, and lacunarity only enters, through Proposition~\ref{prop:blockIII}, in
the sufficiency part.

\subsection{Random sequences: an exact criterion}\label{sec:eta0}

The rates of Models~I and~II hold for every $\eta>0$, on one event of probability one, for every
contraction and every $f$ satisfying~\eqref{eq:Hbeta}. In the regime where the selection noise dominates,
Theorems~\ref{th:fluct} and~\ref{th:fluctI} give the rate $n^{-1/2}\log n\,\Lambda_\eta(n)$ in the number $n$ of terms. As for
lacunary sequences, the normalisations which hold universally are exactly those allowed by the series of
Theorem~\ref{th:tandori} (Theorem~\ref{th:exact}); the construction of that theorem is embedded along the random
sequence.

\begin{proposition}\label{prop:eta0}
Let $(t_i)_{i\geq1}$ be a strictly increasing sequence of non-negative integers, $\beta>0$, and $d\geq0$ an integer
with $2d+1\geq\beta$. Assume that the indices $i$ with $t_{i+1}-t_i>d$ have density one. Let $\lambda$ be positive and
non-decreasing, with $\sum_n(\log n)^2/\lambda(n)^2=\infty$. There are a unitary operator $U$
of a space $L^2(\mu)$ and $f$ satisfying~\eqref{eq:Hbeta}, with $Pf=0$, such that
\[
  \limsup_{n\to\infty}\frac1{\lambda(n)}\Bigl|\sum_{i\leq n}U^{t_i}f\Bigr|=\infty\quad\text{on a set of measure }\tfrac12 .
\]
\end{proposition}

\begin{proof}
\emph{The space.} Let $\mu$ be the product of the Lebesgue measure on $[0,1]$ and of the uniform measure on
$\{0,1\}$, and write $L^2(\mu)=H_0\oplus H_1$, where $H_0$ and $H_1$ are the subspaces of the functions vanishing
on $\{y=1\}$ and on $\{y=0\}$ respectively; each of them is isometric to $L^2[0,1]$, hence infinite-dimensional.
Let $\widetilde\lambda(m):=\lambda(2m)$, a positive non-decreasing function
with $\sum_{m\geq2}(\log m)^2/\widetilde\lambda(m)^2=\infty$, since
$\sum_{n=2m}^{2m+1}(\log n)^2/\lambda(n)^2\leq8(\log(m+1))^2/\widetilde\lambda(m)^2$ for $m\geq1$. Let $(\varphi_j)_{j\geq1}$ be Tandori's
system for $\widetilde\lambda$ (Section~\ref{sec:tandori}), and $i_1<i_2<\cdots$ the indices
$i$ with $t_{i+1}-t_i>d$; there are infinitely many of them, since they have density one.

\emph{An orthonormal family and a shift.} The integers $t_{i_j}+d$, $j\geq1$, are distinct; let
$e_{t_{i_j}+d}(x,y):=\sqrt2\,\varphi_j(x)\mathbf 1_{\{y=0\}}$, an orthonormal family in $H_0$. For the other $m\in\Z$,
choose orthonormal functions $e_m$ in $H_1$, for instance $e_m(x,y):=\sqrt2\,e(l_mx)\mathbf 1_{\{y=1\}}$ with distinct
integers $l_m$. Since $H_0\perp H_1$, the family $(e_m)_{m\in\Z}$ is orthonormal. Let $H$ be its closed span. The map
$e_m\mapsto e_{m+1}$ permutes this orthonormal basis of $H$ and extends to a unitary operator of $H$; let $U$ be this
operator on $H$, and $U:=I$ on $H^\perp$. Then $U$ is unitary.

\emph{The function $f$.} Since $\langle U^he_0,e_0\rangle=\mathbf 1_{\{h=0\}}$ for $h\in\Z$, the spectral measure of
$e_0$ is the Lebesgue measure on $\T$. Let $f:=(I-U)^de_0=\sum_{l=0}^d\binom dl(-1)^le_l$. Then
$\langle U^hf,f\rangle=\int_\T e(h\theta)|1-e(\theta)|^{2d}d\theta$, so $\sigma_f$ has density
$|1-e(\theta)|^{2d}\leq(2\pi|\theta|)^{2d}$ by~\eqref{eq:dist}. For $0<\delta\leq\frac12$, since $2d+1\geq\beta$,
$\sigma_f(\{|\theta|\leq\delta\})\leq2(2\pi)^{2d}\delta^{2d+1}\leq2(2\pi)^{2d}\delta^\beta$: $f$ satisfies~\eqref{eq:Hbeta}.
Since $U$ is unitary and $\sigma_f(\{0\})=0$, $Pf=0$.

\emph{The sums on $\{y=0\}$.} Among the $e_m$, only those with $m=t_{i_j}+d$ do not vanish on $\{y=0\}$. Now
$U^{t_i}f=\sum_{l=0}^d\binom dl(-1)^le_{t_i+l}$, and $t_i+l=t_{i_j}+d$ with $0\leq l\leq d$ forces
$t_{i_j}\leq t_i\leq t_{i_j}+d$, hence $i=i_j$, since $(t_i)$ is strictly increasing and $t_{i_j+1}>t_{i_j}+d$; then
$l=d$, with coefficient $(-1)^d$. Hence, on $\{y=0\}$, $U^{t_i}f=(-1)^d\sqrt2\,\varphi_j(x)$ if $i=i_j$, and
$U^{t_i}f=0$ if $i$ is not one of the $i_j$, so that
\[
  \sum_{i\leq n}U^{t_i}f=(-1)^d\sqrt2\sum_{j\leq m_n}\varphi_j(x),\qquad m_n:=\#\{j:i_j\leq n\}.
\]

\emph{From $m$ to $n$.} For $m\geq1$, $m_{i_m}=m$. By the density assumption, $m_n/n\to1$, hence
$i_m/m=i_m/m_{i_m}\to1$, so that $i_m\leq2m$ for $m$ large, and $\lambda(i_m)\leq\lambda(2m)=\widetilde\lambda(m)$. Therefore,
on $\{y=0\}$ and for $m$ large,
\[
  \frac1{\lambda(i_m)}\Bigl|\sum_{i\leq i_m}U^{t_i}f\Bigr|\geq\frac{\sqrt2}{\widetilde\lambda(m)}\Bigl|\sum_{j\leq m}\varphi_j(x)\Bigr| .
\]
By Tandori's theorem for $\widetilde\lambda$, the $\limsup$ in $m$ of the right-hand side is infinite for almost every $x\in[0,1]$, which
gives the claim on $\{y=0\}$, a set of measure $\frac12$.
\end{proof}

\begin{theorem}[An exact criterion for random sequences]\label{th:exact}
Consider one of the following settings, in which the power $n^{-1/2}$ is reached:
\begin{enumerate}
\item[(a)] Model~II with the windows of Corollary~\ref{cor:windows}, $\sum_{k<N}\sqrt{\kappa_\beta(L_k)}=O\bigl(\sqrt N\log(N+2)\bigr)$, for instance
  $L_k\asymp(k+1)^\delta$ with $\delta\min(\beta,2)\geq1$; let $t_i:=n_{i-1}$;
\item[(b)] Model~I with $p_k=(k+1)^{-\alpha}$, $0<\alpha<1$, and $\beta\geq1-\alpha$; let $t_i:=a_i$;
\item[(c)] Model~I with the Cram\'er probabilities of Example~\ref{ex:cramer} and $\beta\geq1$; let $t_i:=a_i$.
\end{enumerate}
For $f\in L^2(\mu)$, let $Z_nf:=\sum_{i\leq n}T^{t_i}(f-Pf)$. There is an event of probability one on which, for every
positive non-decreasing function $\lambda$ on $\mathbb N^*$, the following are equivalent:
\begin{enumerate}
\item[(i)] for every contraction $T$ of every space $L^2(\mu)$ and every $f$ satisfying~\eqref{eq:Hbeta},
  $Z_nf=o(\lambda(n))$ $\mu$-almost everywhere;
\item[(ii)] $\sum_{n\geq2}(\log n)^2/\lambda(n)^2<\infty$.
\end{enumerate}
If~(ii) fails, (i) already fails for a unitary operator $U$ and a function $f$ satisfying~\eqref{eq:Hbeta} with
$Pf=0$, for which $\limsup_n|Z_nf|/\lambda(n)=\infty$ on a set of measure $\frac12$.
\end{theorem}

\begin{proof}
\emph{Necessity.} Assume that~(ii) fails, and let $d$ be the least integer with $2d+1\geq\beta$. By
Proposition~\ref{prop:eta0}, it suffices that the indices $i$ with $t_{i+1}-t_i>d$ have density one. We check this
almost surely for each $d\geq1$ (for $d=0$ it is trivial); a countable intersection then gives one event for all
$\beta$, which does not depend on $\lambda$.

\emph{Large gaps in setting~(a).} Here $t_i=n_{i-1}$. Let $B_k:=\mathbf 1_{\{n_{k+1}-n_k\leq d\}}$. One has
$n_{k+1}\geq u_{k+1}>u_k+l_k\geq n_k$, and $n_{k+1}$ is independent of $n_k$ and uniform on $L_{k+1}$ values, at most $d$
of which lie in $(n_k,n_k+d]$; hence $\EE B_k\leq d/L_{k+1}\leq d\sqrt{\kappa_\beta(L_{k+1})}$, since $L^{-1}\leq\sqrt{\kappa_\beta(L)}$ for $L\geq1$, and
$N^{-1}\sum_{k<N}\EE B_k\leq dN^{-1}\sum_{k\leq N}\sqrt{\kappa_\beta(L_k)}=O\bigl(N^{-1/2}\log(N+2)\bigr)\to0$. Since $B_k$ only depends on $(n_k,n_{k+1})$, the
sequences $(B_{2k})_{k\geq0}$ and $(B_{2k+1})_{k\geq0}$ consist of independent variables with values in $\{0,1\}$. By
the strong law of large numbers for bounded independent variables, $K^{-1}\sum_{k<K}(B_{2k}-\EE B_{2k})\to0$ almost
surely, and likewise for the odd indices; since $N^{-1}\sum_{k<N}\EE B_k\to0$, $N^{-1}\sum_{k<N}B_k\to0$ almost surely, which is the
density condition.

\emph{Large gaps in settings~(b) and~(c).} Here $t_i=a_i$, and $a_{i+1}-a_i\leq d$ if and only if $X_{a_i+r}=1$ for some $1\leq r\leq d$. Hence
the number of indices $i$ with $a_i<N$ and $a_{i+1}-a_i\leq d$ is $\sum_{k<N}\chi_k$, where
$\chi_k:=X_k\mathbf 1_{\{X_{k+1}+\cdots+X_{k+d}>0\}}$. The variable $\chi_k$ only depends on $X_k,\ldots,X_{k+d}$, so, for
each residue $c$ modulo $d+1$, the $\chi_k$ with $k\equiv c$ are independent. Moreover
$\EE\chi_k\leq p_k\sum_{r=1}^dp_{k+r}\leq d\,p_k\sup_{l>k}p_l=o(p_k)$, since $p_k\to0$, and
$\operatorname{Var}\chi_k\leq\EE\chi_k\leq p_k$. As in the proof of Lemma~\ref{lem:AN}, $\sum_kp_k/P_{k+1}^2<\infty$; by
Kolmogorov's criterion, the series $\sum_{k\equiv c}(\chi_k-\EE\chi_k)/P_{k+1}$ converges almost surely, and Kronecker's
lemma, applied along the class of $c$ with the non-decreasing normalisation $P_{k+1}\leq P_N$, gives
$\sum_{k<N,\,k\equiv c}(\chi_k-\EE\chi_k)=o(P_N)$. Summing over the $d+1$ classes, and using
$\sum_{k<N}\EE\chi_k=o(P_N)$, which follows from $\EE\chi_k=o(p_k)$ and $P_N\to\infty$, we get
$\sum_{k<N}\chi_k=o(P_N)=o(|A_N|)$ by Lemma~\ref{lem:AN}. With $N=a_n+1$, for which $|A_N|=n$, the number of
indices $i\leq n$ with $a_{i+1}-a_i\leq d$ is $o(n)$.

\emph{Sufficiency.} Fix $\omega$ in the events of Theorem~\ref{th:fluct} (setting~(a)), or of
Theorem~\ref{th:fluctI} and Lemma~\ref{lem:AN} (settings~(b) and~(c)), a contraction $T$ and $f$
satisfying~\eqref{eq:Hbeta}, and let $g:=f-Pf$, so that $Pg=0$ and $g$ satisfies~\eqref{eq:Hbeta}. We show that
\begin{equation}\label{eq:maxZ}
  \Bigl\|\max_{k\leq n}|Z_kf|\Bigr\|_2\leq C\sqrt n\log(n+2),\qquad n\geq1,
\end{equation}
where $C$ depends on $\omega$, $T$ and $f$. This gives the claim: if~(ii) holds, then, since $\lambda$ is
non-decreasing, $\sum_{2^{j-1}\leq n<2^j}(\log n)^2/\lambda(n)^2\geq2^{j-1}((j-1)\log2)^2/\lambda(2^j)^2$, so that
$\sum_j2^jj^2/\lambda(2^j)^2<\infty$; by~\eqref{eq:maxZ} and Beppo Levi's theorem, $\max_{k\leq2^{j+1}}|Z_kf|=o(\lambda(2^j))$
almost everywhere, and $|Z_nf|/\lambda(n)\leq\max_{k\leq2^{j+1}}|Z_kf|/\lambda(2^j)$ for $2^j\leq n<2^{j+1}$.

In setting~(a), $Z_kf=W_k+R_kg$, with $W_k:=\sum_{\ell<k}T^{u_\ell}M_{L_\ell}g$ and $R_kg$ as in
Section~\ref{sec:modelII}. By Lemma~\ref{lem:dirichlet},
\[
  \Bigl\|\max_{k\leq n}|W_k|\Bigr\|_2\leq\sum_{\ell<n}\|T^{u_\ell}M_{L_\ell}g\|_2\leq C\sum_{\ell<n}\sqrt{\kappa_\beta(L_\ell)}
  \leq C\sqrt n\log(n+2).
\]
By~\eqref{eq:maxR}, $\|\max_{k\leq n}|R_kg|\|_2\leq C\|g\|_2\sqrt n\,[\log(n+2)+\sqrt{\vartheta_{2n}}]\leq C\sqrt n\log(n+2)$,
since $\vartheta_{2n}=O(\log n)$.

In settings~(b) and~(c), $(p_k)$ is non-increasing and $p_k\to0$. Let $S_j:=\sum_{m<j}T^mg$,
$D(j):=\|\max_{\ell\leq j}|S_\ell|\|_2$, $W_N:=\sum_{m<N}p_mT^mg$ and $M:=a_n+1$. For $k\leq n$,
$Z_kf=\sum_{m<a_k+1}X_mT^mg=W_{a_k+1}+R_{a_k+1}g$ and $a_k+1\leq M$. Since $|A_M|=n$, Lemma~\ref{lem:AN} gives $P_M\leq2n$
for $n$ large, hence $M\leq Cn^{1/(1-\alpha)}$ in setting~(b) and $M\leq Cn\log(n+2)$ in setting~(c); in particular
$\log M\leq C\log(n+2)$. The bound obtained in the proof of Theorem~\ref{th:fluctI}, before the summation
step, gives $\|\max_{m\leq M}|R_mg|\|_2\leq C\Phi_M\|g\|_2+M^{-1}\|g\|_2\leq C\sqrt n\log(n+2)$ for $M\geq M_1(\omega)$; the
finitely many remaining $n$ are absorbed into $C$. For the expectation,
Abel's summation gives, for $m\leq M$,
\[
  W_m=p_{M-1}S_m+\sum_{j=1}^{M-1}(p_{j-1}-p_j)S_{\min(j,m)},
\]
hence
\[
  \Bigl\|\max_{m\leq M}|W_m|\Bigr\|_2\leq p_{M-1}D(M)+\sum_{j=1}^{M-1}(p_{j-1}-p_j)D(j).
\]
Proposition~\ref{prop:ES} gives $D(j)\leq C\,d_\beta(j)$. In setting~(b), $D(j)\leq Cj^{(1+\alpha)/2}$, since
$\beta\geq1-\alpha$ and $\alpha>0$, and $p_{j-1}-p_j\leq\alpha j^{-1-\alpha}$; hence $\|\max_{m\leq M}|W_m|\|_2\leq CM^{(1-\alpha)/2}\leq C\sqrt n$.
In setting~(c), $\beta\geq1$ gives $D(j)\leq C\sqrt j\log(j+2)$, and $p_{j-1}-p_j\leq C/(j(\log j)^2)$ for $j\geq4$, hence
$\|\max_{m\leq M}|W_m|\|_2\leq C\sqrt M\leq C\sqrt n\log(n+2)$. This proves~\eqref{eq:maxZ}.
\end{proof}

For $\lambda(n)=\sqrt n(\log n)^{3/2}(\log\log n)^{(1+\eta)/2}$, $n\geq16$ (and $\lambda(n):=\lambda(16)$ for $n<16$), the series
in~(ii) converges if and only if $\eta>0$, as in Section~\ref{sec:tandori}: in the settings of
Theorem~\ref{th:exact}, the rate $n^{-1/2}\log n\,\Lambda_\eta(n)$ holds universally for every $\eta>0$ and fails for
$\eta=0$. The pair $(U,f)$ of Proposition~\ref{prop:eta0} depends on the realisation and on $\lambda$, which is allowed, since the statements of Sections~\ref{sec:modelI}
and~\ref{sec:modelII} are universal. Propositions~\ref{prop:barrierI}
and~\ref{prop:barrierII} give obstructions for a fixed system, $T=-I$. Proposition~\ref{prop:eta0} allows the
system to depend on the draw. Comparing these lower bounds alone does not determine the sharp rate for systems
fixed in advance.

\section{Discussion}\label{sec:discussion}

\begin{enumerate}
\item \emph{Universality.} The events of probability one ($\Omega_0$, $\Omega_1$, $\Omega_{\mathrm I}$) depend only on the random sequence; the spectral
  condition is used only for the expectation, which does not depend on $\omega$.
\item \emph{The power $n^{-1/2}$.} For Bernoulli selections with $p_k\to0$ and for windows of even length, it is
  produced by the selection noise (Propositions~\ref{prop:barrierI} and~\ref{prop:barrierII}); in the settings of
  Theorem~\ref{th:exact}, the necessity part of that theorem shows that it cannot be improved. It is attained, up to logarithmic factors, for the windows of
  Corollary~\ref{cor:windows} and, for Bernoulli selections, for the Cram\'er model with $\beta\geq1$ and
  for the power densities $p_k=(k+1)^{-\alpha}$, $0<\alpha<1$, with $\beta\geq1-\alpha$
  (Corollary~\ref{cor:power}); under the hypotheses of Theorem~\ref{th:exact}, the logarithmic factors are
determined in Section~\ref{sec:log}. Under~\eqref{eq:CI}
  alone, $\log N$ need not be comparable to $\log n$, $n=|A_N|$ (for instance if $P_N\asymp(\log N)^b$), and
  Theorem~\ref{th:modelI} then gives a weaker power of $n$.
\item \emph{Optimality.} The powers are optimal: when the expectation dominates in Model~I, for the power densities and
  the Cram\'er model (Proposition~\ref{prop:smallbeta}), for the window exponent $r_{\mathrm{II}}=\min(\delta\beta'/2,1/2)$ over all admissible
  base points (Propositions~\ref{prop:rII} and~\ref{prop:barrierII}), and in the noise regime
  (Propositions~\ref{prop:barrierI} and~\ref{prop:barrierII}). For the centred sums, under the
  hypotheses of Theorem~\ref{th:tandori} (lacunary sequences and the decay condition) and of
  Theorem~\ref{th:exact} (random sequences in the regimes of rate $n^{-1/2}$), the positive non-decreasing
  normalisations $\lambda$ which hold universally are exactly those with $\sum_n(\log n)^2/\lambda(n)^2<\infty$. Hence
  the resulting rates for the averages, those of Theorem~\ref{th:modelIII} and $n^{-1/2}\log n\,\Lambda_\eta(n)$, are
  optimal up to $(\log\log n)^{\eta/2}$. This concerns the averages as a whole: the failure of a normalisation for
  the full sums does not by itself show that each separate estimate, for the expectation or for the
  fluctuation, is optimal. In the slow regimes, Propositions~\ref{prop:smallbeta} and~\ref{prop:rII}
  rule out universal rates $o(N^{-\beta/2})$ and $o\bigl(\sqrt{\kappa_\beta(N^\delta)}\bigr)$, respectively.
  The corresponding $O(\cdot)$ bounds and the sharp logarithmic factors in these regimes are
  beyond the scope of this paper.
\item \emph{Local versus global spectral conditions.} Under the hypotheses of Models~I and~II
  used in the convergence theorems, the expectation is estimated using kernels concentrated near
  $\theta=0$. The only spectral hypothesis is a local bound at zero on a spectral
  majorant of $f-Pf$. For
  deterministic lacunary sequences (Model~III), a global decay condition on $\hat\sigma_f$ provides a
  sufficient criterion, sharp for the block bound (Example~\ref{ex:sharp}), and~\eqref{eq:Hbeta} alone
  does not even give convergence to zero (Example~\ref{ex:cantor}); neither does the Rajchman property
  (Example~\ref{ex:rajchman}), even for a spectral measure vanishing near $\theta=0$ (Example~\ref{ex:gap}). The
  windows of Model~II interpolate between the two situations: as the windows shrink, the information
  needed moves away from $\theta=0$ (Remark~\ref{rem:slow}).
\end{enumerate}

\end{document}